\documentclass[11pt,centertags,oneside]{amsart}
\usepackage{amsmath,amssymb,amsthm,mathtools,mathrsfs}
\usepackage[OT1]{fontenc}
\usepackage{charter,microtype,enumitem,booktabs,graphicx}
\usepackage[a4paper,width=16.5cm,top=2.65cm,bottom=2.65cm]{geometry}
\usepackage[hidelinks]{hyperref}
\hypersetup{pdftitle={Finite Markov partitions and conformal graph-directed Markov systems for complex continued fractions},pdfauthor={Kangrae Park},pdfkeywords={complex continued fractions, finite Markov partitions, imaginary quadratic fields}}
\numberwithin{equation}{section}
\allowdisplaybreaks
\setlist{topsep=3pt,itemsep=2pt}
\newtheorem{thm}{Theorem}[section]
\newtheorem{prop}[thm]{Proposition}
\newtheorem{lem}[thm]{Lemma}
\newtheorem{cor}[thm]{Corollary}
\theoremstyle{definition}

\theoremstyle{remark}
\newtheorem{rem}[thm]{Remark}
\newcommand{\C}{\mathbb C}
\newcommand{\R}{\mathbb R}
\newcommand{\Q}{\mathbb Q}
\newcommand{\Z}{\mathbb Z}
\newcommand{\Ocal}{\mathcal O}
\newcommand{\Pcal}{\mathcal P}
\title[Markov partitions and conformal coding for complex continued fractions]{Finite Markov partitions and conformal graph-directed Markov systems for complex continued fractions}
\author{Kangrae Park}
\address{Department of Mathematical Sciences, Seoul National University}
\email{kangrae.park@snu.ac.kr}
\date{December 9, 2026}
\begin{document}

\begin{abstract}
Let $K=\Q(i\sqrt d)$, where $d>0$ is square-free. For $d\ne15$, we construct finite Markov partitions and finitely primitive conformal graph-directed Markov systems for complex continued fraction algorithms associated with fundamental domains satisfying certain arithmetic and geometric conditions. Every cylinder range is a union of cells, even for cylinders of zero area. Both constructions extend to the rectangular and Dirichlet--Voronoi algorithms for $d=15$, where we accelerate the dynamics to obtain uniform contraction.

Let $S$ consist of points with infinite expansions avoiding the digit zero. The Hausdorff dimension of $S$ is the unique zero of the pressure of the associated system. We have $\dim_H S=2$ if $K$ is norm-Euclidean and $1<\dim_H S<2$ otherwise.
\end{abstract}
\maketitle
\enlargethispage{2pt}

\section{Introduction}

Complex continued fraction algorithms have infinitely many branches. The cylinder range of a word consists of all possible remainders after that word. It determines which digits can follow. We seek a single finite Markov partition such that every cylinder range is a union of cells, even when the cylinder has zero area. We also seek to code infinite expansions containing no zero digit by a conformal graph-directed Markov system (CGDMS) with finitely many vertices. We call the points with such expansions survivors.

For the rectangular and Dirichlet--Voronoi algorithms, the continued fraction map $T$ satisfies $|T'(z)|=|z|^{-2}$ on each branch. Over the five norm-Euclidean imaginary quadratic fields, the closed fundamental domains lie in the open unit disk, so $T$ expands uniformly. Over every other imaginary quadratic field, both domains extend beyond the unit circle. For either domain $I$, inversion maps the nonempty open set $\{z\in I^\circ:|z|>1\}$ into $I^\circ$. Every point in this set has first digit zero, so $T(z)=1/z$ and $T^2(z)=z$. The continued fraction expansion can fail to converge on sets of positive measure~\cite[Section 7]{ENN22}.

Fix square-free $d>0$, put $K=\Q(i\sqrt d)$, and let
\[
 B=\{z:|\Re z|<1/2,\ |z|<1\}.
\]
For $d\ne15$, let $I$ be a Jordan fundamental domain for translations by the ring of integers of $K$. Suppose that $0\in I^\circ$, that $I$ lies in the strip $|\Re z|\le1/2$, and that the signs of finitely many integral Hermitian forms determine the choice of representatives as in~\ref{it:domain-arithmetic}. Theorem~\ref{thm:main}\textup{(i)} gives both constructions whenever $I\subseteq\overline B$ or $\overline B\subseteq I$.

For a fixed non-norm-Euclidean field $K$ with $d\ne15$, the set of survivors in $\C$ whose orbits avoid the boundary is the same for all such domains. The algorithms agree digit by digit on this set. A single finitely primitive CGDMS with three or five vertices and one digit per edge codes these orbits (Proposition~\ref{prop:variation}\textup{(iii)} and Subsection~\ref{subsec:common}). Theorem~\ref{thm:main}\textup{(ii)} covers the rectangular and Dirichlet--Voronoi algorithms over every imaginary quadratic field, with acceleration at $d=15$. In both parts, the pressure determines the Hausdorff dimension of the survivor set. In the norm-Euclidean cases this set has full measure. In every other imaginary quadratic field, almost every orbit eventually enters a two-cycle, yet the survivor set has Hausdorff dimension strictly between one and two.

\medskip
\noindent\emph{Related work.} Hurwitz~\cite{Hurwitz1887} introduced nearest-integer complex continued fractions over the Gaussian and Eisenstein integers. Lakein~\cite{Lakein1973} treated eight rectangular and hexagonal algorithms over the five norm-Euclidean imaginary quadratic fields. For natural extensions and ergodic properties of these maps, see~\cite{EINN19,ENN22,ENN23}. Ei--Nakada--Natsui~\cite[Theorem 3.4]{ENN23} proved that the ranges of positive-area cylinders have only finitely many distinct interiors. Kim--Lee--Lim~\cite[Definition 3.3 and Proposition 3.8]{KLL25} constructed compatible finite Markov partitions with regular CW-structures for all five Dirichlet--Voronoi maps. Theorem~\ref{thm:main}\textup{(ii)} gives compatible partitions with $O(d^4)$ cells for both standard algorithms over every imaginary quadratic field and every choice of representatives given by a union of relatively open faces.

Yuri~\cite{Yuri1986} gave sufficient conditions for a map with finite range structure to have the weak Bernoulli property. Abrams~\cite[Section 4]{Abrams22} constructed finite partitions for several complex continued fraction algorithms over the Gaussian integers. One way to prove finite range is to control the forward images of the boundary. For Iwasawa continued fractions with domains bounded by pieces of finitely many spheres and hyperplanes, Lukyanenko--Vandehey~\cite[Section 3]{LV25} proved that finite range modulo null sets is equivalent to \emph{serendipity}. This condition requires the union of the forward images of the boundary to stabilize after finitely many steps and its complement in the domain to have finitely many connected components. Kalle--S\'elley--Thuswaldner~\cite[Theorem 3.1 and Section 4]{KST25} used generalized circles of fixed discriminant to prove finite range modulo null sets for complex $\boldsymbol\alpha$-Hurwitz maps with admissible rational parameters. For ergodicity and convergence of Iwasawa continued fractions, see~\cite{LV2023,LV2024}.

Dalaklis--He~\cite{DH26} constructed a finitely irreducible CGDMS for the Gaussian Hurwitz map with connecting words of length two and finiteness parameter $1$. All the systems in Theorem~\ref{thm:main} are finitely primitive and have the same finiteness parameter. Bruin and Todd~\cite{BT12} compare notions of pressure for interval maps with infinitely many branches. For results on large digits, see~\cite{BP26,BGRH2025,GR21,HX25,Kirsebom2021}. For Hausdorff dimension under digit restrictions, see~\cite{GRGood2020,NT25,Park26}.

The map over the Eisenstein integers introduced by Kaneiwa, Shiokawa and Tamura (KST)~\cite{KST1976} restricts to the Gauss map on $[0,1)$. For its natural extension, see~\cite{ENN25}. Other constructions include expansions over discrete subrings of $\C$~\cite{Dani2015,DN14} and an algorithm with variable partial numerators over arbitrary imaginary quadratic fields~\cite{Martin2023}. See also~\cite{Nakada1988,Schmidt1982,Schweiger2000,Tanaka1985}.

\medskip
\noindent\emph{Setting and main results.} Write $z=x+i\sqrt d\,t$. The ring of integers $\Ocal_d$ of $K$ is $\Z+i\sqrt d\,\Z$ for $d\equiv1,2\pmod4$ and $\Z+\omega_d\Z$, $\omega_d=(1+i\sqrt d)/2$, for $d\equiv3\pmod4$. The norm-Euclidean cases correspond to $d\in\mathcal E:=\{1,2,3,7,11\}$.
The closed rectangular and hexagonal domains are
\begin{equation}\label{eq:rectdomains}
I_{d,R}=\begin{cases}
\{|x|\le1/2,\ |t|\le1/2\},&d\equiv1,2\pmod4,\\
\{|x|\le1/2,\ |t|\le1/4\},&d\equiv3\pmod4,
\end{cases}
\end{equation}
\begin{equation}\label{eq:hex}
I_{d,H}=\left\{z:|x|\le\frac12,\ |x+dt|,\ |-x+dt|\le\frac{d+1}{4}\right\}
\quad(d\equiv3\pmod4).
\end{equation}
The Dirichlet--Voronoi domain is $I_{d,R}$ for $d\equiv1,2\pmod4$ and $I_{d,H}$ otherwise. By a \emph{strict fundamental domain} we mean a set $I'$ with $I^\circ\subseteq I'\subseteq I$ whose translates by $\Ocal_d$ partition $\C$. The standard half-open domain is obtained by replacing each inequality $|u|\le c$ by $-c\le u<c$. More generally, we allow any strict domain that is a union of \emph{relatively open faces} of $I$. These are the interior, the sides without their endpoints, and the individual vertices.

For each admissible $\star\in\{R,H\}$, write $\mathrm{CF}(d,\star)$ for the algorithm on $I_{d,\star}$ with strict domain $I'$.

More generally, let $I$ be a compact Jordan fundamental domain for translations by $\Ocal_d$, and let $I'$ be a strict fundamental domain with $0\in I'$.

Put $U=I^\circ$, $r_I=\max_I|z|$, and let $[w]$ be the unique lattice element with $w-[w]\in I'$. On $I$ put $T(0)=0$ and $T(z)=1/z-[1/z]$ for $z\ne0$. We call $T^j(z)$ the $j$-th \emph{remainder} of $z$, with $T^0(z)=z$. The branches $g_a(z)=1/z-a$ and $h_a(y)=1/(y+a)$ are mutually inverse on the Riemann sphere. The \emph{digit set} $O_a=\{z\in I\setminus\{0\}:[1/z]=a\}$ may be nonempty for $a=0$ when $d\notin\mathcal E$. For a finite word $\mathbf a=(a_1,\ldots,a_n)$, define its \emph{cylinder} and \emph{cylinder range} by
\[
\begin{aligned}
C_{\mathbf a}&=\{z\in I:T^{j-1}(z)\ne0,\ [1/T^{j-1}(z)]=a_j,\ 1\le j\le n\},\\
R_{\mathbf a}&=T^n(C_{\mathbf a}),\quad R_{\varnothing}=I.
\end{aligned}
\]
The inverse on $R_{\mathbf a}$ is $h_{\mathbf a}=h_{a_1}\circ\cdots\circ h_{a_n}$. The last remainder may be zero. Write $R_{\mathbf a}(I')$ for the range obtained by restricting the initial point to $I'$ and $R_{\varnothing}(I')=I'$; write $R_{\mathbf a}(I)$ for the original range. Their common interior $R_{\mathbf a}^{\circ}$, called the \emph{open cylinder range}, consists of the final remainders of paths with all remainders in $U$.

\begin{figure}[htbp]
\centering
\newcommand{\orbitpanel}[1]{\makebox[.2\linewidth][c]{%
  \includegraphics[viewport=#1,clip,height=.18\linewidth]{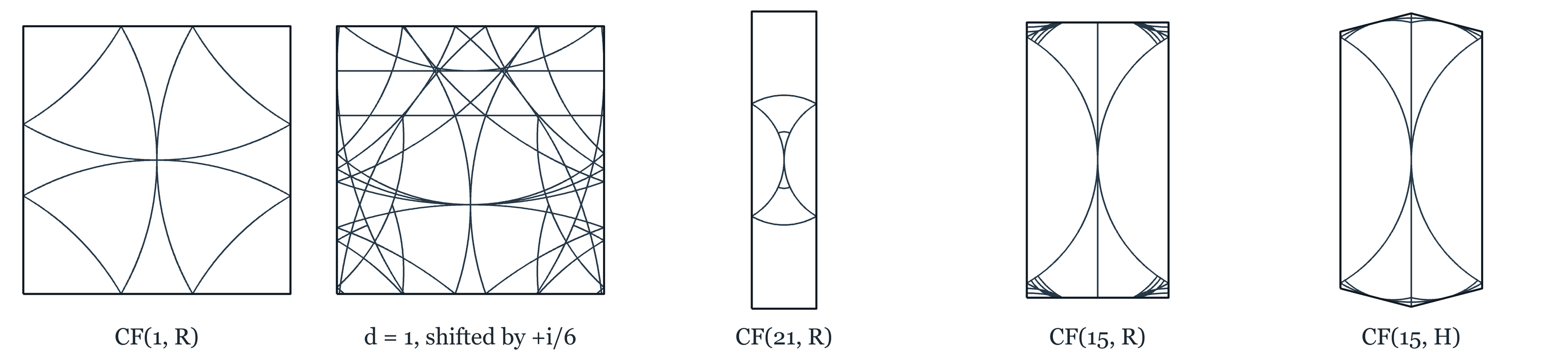}}}
\orbitpanel{38 114 572 643}%
\orbitpanel{648 114 1182 643}%
\orbitpanel{1455 86 1595 672}%
\orbitpanel{1990 107 2280 651}%
\orbitpanel{2600 90 2890 668}\par
\vspace{.008\linewidth}%
\includegraphics[viewport=0 0 3050 62,clip,width=\linewidth]{ccffr-boundary-orbits.png}
\caption{Forward orbits of fundamental domain boundaries.}
\label{fig:boundary-orbits}
\end{figure}

We consider all transitions $z\mapsto g_a(z)$ with $z\in I\setminus\{0\}$, $a\in\Ocal_d$ and $g_a(z)\in I$, independently of the boundary choice. Such a transition is called \emph{neutral} if $|z|=|g_a(z)|=1$. Figure~\ref{fig:boundary-orbits} illustrates the forward orbits of the boundaries of several fundamental domains under these transitions.

A \emph{finite cell structure} $\Pcal$ on $I$ is the set of open cells of a finite regular CW complex with underlying space $I$, as in~\cite[Section 3.1]{KLL25}. We call $\Pcal$ a \emph{finite Markov partition} if $\{0\}\in\Pcal$, $I'$ is a union of cells, and for every $a\in\Ocal_d$ and $P\in\Pcal$, either $h_a(P)\cap I=\varnothing$ or $h_a(P)\subseteq Q$ for some $Q\in\Pcal$.

A line is \emph{$K$-rational} if it has an equation $ux+vt+w=0$ with $u,v,w\in\Q$, $(u,v)\ne(0,0)$; a convex polygon is $K$-rational if its side lines are $K$-rational.

An \emph{integral Hermitian form} is a function $A|z|^2+2\Re(\overline b z)+C$, where $A,C\in\Z$ and $b\in\Ocal_d$. Its \emph{discriminant} is $|b|^2-AC$. We call a circle or line that is the zero set of such a form of positive discriminant an \emph{integral generalized circle}.

\begin{enumerate}[label=\textup{(\Alph*)}]
\item\label{it:domain-arithmetic} \emph{Arithmetic condition.} The strict fundamental domain $I'$ is obtained by taking finitely many unions, intersections and complements in $\C$ of sets of the form
\[
 \{z\in\C:H(z)>0\},\quad \{z\in\C:H(z)=0\},
\]
where $H$ is an integral Hermitian form.
\end{enumerate}

For a fixed strict fundamental domain $I'$, define the \emph{survivor set} by
\[
 S=S(I)=\{z\in I':T^j(z)\ne0,\ [1/T^j(z)]\ne0\ \text{for every }j\ge0\}.
\]
The set of \emph{regular survivors}
\[
 S_{\rm reg}(I)=\{z\in S(I):T^j(z)\in U\text{ for every }j\ge0\}
\]
is independent of the boundary choice.

A \emph{graph-directed Markov system} (GDMS) consists of a directed multigraph with a finite vertex set $V$ and a countable edge set $E$, nonempty compact metric spaces $X_v$ for $v\in V$, injective maps
\[
 \phi_e:X_{t(e)}\to X_{i(e)},\quad \sup_{e\in E}\operatorname{Lip}(\phi_e)<1,
\]
and an incidence matrix $A:E\times E\to\{0,1\}$ with $A_{ef}=1$ only if $t(e)=i(f)$. Here $i(e)$ and $t(e)$ are the initial and terminal vertices of $e$.

Following~\cite[Definition~3.1]{CLU19}, we call the system \emph{conformal} (CGDMS) if each $X_v\subset\C$ is connected with $X_v=\overline{X_v^\circ}$, the \emph{open set condition}
\[
 \phi_e(X_{t(e)}^\circ)\cap\phi_f(X_{t(f)}^\circ)=\varnothing\quad(e\ne f)
\]
holds, and there are domains $Y_v\supset X_v$ such that each $\phi_e$ extends to a conformal embedding of $Y_{t(e)}$ into $Y_{i(e)}$. We do not assume a uniform interior cone condition.

A word $\mathbf e=(e_1,\ldots,e_n)\in E^n$, $n\ge1$, is \emph{admissible} if $A_{e_j e_{j+1}}=1$ for every $1\le j<n$. For such a word, put $|\mathbf e|=n$, $t(\mathbf e)=t(e_n)$ and $\phi_{\mathbf e}=\phi_{e_1}\circ\cdots\circ\phi_{e_n}$. The system is \emph{maximal} if $A_{ef}=1$ whenever $t(e)=i(f)$. The system is \emph{finitely primitive} if some finite family of admissible words of a common length $N\ge1$ contains, for every $e,f\in E$, a word $\mathbf w$ such that $e\mathbf w f$ is admissible.

For each $v\in V$, let $J_v$ consist of the unique points in the intersections
\[
 \bigcap_{n\ge1}\phi_{e_1\cdots e_n}(X_{t(e_n)})
\]
over all infinite admissible paths starting at $v$. The \emph{limit set} of the system is $J=\bigcup_{v\in V}J_v$.

In our systems each vertex $W$ is a bounded domain in $\C$. Choose translations $c_W$ so that the compact vertex sets $X_W=c_W+\overline W$ are pairwise disjoint, with $c_U=0$ whenever $U$ is a vertex. The limit set in the original coordinates is $J_{\rm phys}=\bigcup_W(J_W-c_W)$. Each edge corresponds to an inverse branch $h_{\mathbf a}$ associated with a finite digit word $\mathbf a$.

For $t\ge0$, the partition sums $Z_n(t)$ and the \emph{pressure} $P(t)$ are given by
\[
 Z_n(t)=\sum_{|\mathbf e|=n}\|\phi_{\mathbf e}'\|_{\infty,X_{t(\mathbf e)}}^t,\quad
 P(t)=\lim_{n\to\infty}\frac{\log Z_n(t)}{n}.
\]
The sum runs over all admissible words of length $n$. The \emph{finiteness parameter} is $\inf\{t\ge0:Z_1(t)<\infty\}$.

Recall that $B$ is the intersection of the open unit disk with the strip $|\Re z|<1/2$.
\begin{thm}\label{thm:main}\label{prop:polygons15}
Suppose that one of the following holds.
\begin{enumerate}[label=\textup{(\roman*)},nosep]
\item $d\ne15$, $0\in U$ and $I'$ satisfies~\ref{it:domain-arithmetic}. The domain $I$ satisfies
\[
 I\subseteq\{z:|\Re z|\le1/2\},\qquad
 \text{either } I\subseteq\overline B\ \text{ or }\ \overline B\subseteq I.
\]
\item The algorithm is $\mathrm{CF}(d,\star)$ for any $d$, including $15$, with $I'$ a union of relatively open faces.
\end{enumerate}
There is a finite Markov partition $\Pcal$ of $I$. For every finite word $\mathbf a$, both $R_{\mathbf a}(I)$ and $R_{\mathbf a}(I')$ are unions of cells. The algorithm admits a maximal, finitely primitive CGDMS with $Z_1(t)<\infty$ exactly for $t>1$. Its pressure satisfies $P(1)=+\infty$ and has a unique zero $\delta$, with $0<P(t)<\infty$ for $1<t<\delta$. Moreover,
\[
 \dim_H(S\mathbin\triangle J_{\rm phys})\le1,\qquad
 \dim_H S=\dim_H J=\delta.
\]
If $d\in\mathcal E$, then $S$ is conull in $I'$ and $\delta=2$. Otherwise $S$ has area zero and $1<\delta<2$.

In \textup{(i)} we can use at most two digits per edge. In \textup{(ii)} one can choose $\Pcal$ with $|\Pcal|\le Cd^4$ for an absolute constant $C>0$. The system in \textup{(ii)} is a range graph (Subsection~\ref{subsec:range-graphs}) whose vertices are connected components of open cylinder ranges $R_{\mathbf a}^{\circ}$. It uses single digits for $d\ne15$ and the blocks in~\eqref{eq:induced-blocks} for $d=15$. For this graph,
\[
 \dim_H(S\mathbin\triangle J_U)\le1,\qquad \dim_H J_U=\dim_H J.
\]
\end{thm}

In \textup{(i)}, $I\subseteq\overline B$ implies $J_{\rm phys}=I\setminus K$. If $\overline B\subseteq I$, the regular survivors and their digits agree with those of the Dirichlet--Voronoi algorithm. Subsection~\ref{subsec:examples} treats a family of polygons, the KST algorithm, shifted rectangles and domains bounded in part by circular arcs.

We distinguish contraction on the closed domain from contraction along nonzero digits.

\begin{enumerate}[label=\textup{(\Alph*)},start=2]
\item\label{it:domain-small} \emph{Finite-step contraction.} $I\subseteq\overline B(0,1)$. There exist $m\ge1$ and $\kappa\in(0,1)$ such that, for all $z\in I$ and $(a_1,\ldots,a_m)\in\Ocal_d^m$,
\[
 \begin{gathered}
 (g_{a_j}\circ\cdots\circ g_{a_1})(z)\in I\setminus\Ocal_d\quad(0\le j<m),\\
 (g_{a_m}\circ\cdots\circ g_{a_1})(z)\in I
 \end{gathered}
 \quad\Longrightarrow\quad
 \prod_{j=0}^{m-1}\bigl|(g_{a_j}\circ\cdots\circ g_{a_1})(z)\bigr|^2\le\kappa.
\]
Here the empty composition is the identity.

\item\label{it:domain-gap} \emph{Inversion and neutral transitions.} $I\subseteq\{z:|\Re z|\le b_0\}$ for some $b_0<1$, and
\[
 z\in I,\quad |z|>1\ \Longrightarrow\ 1/z\in U.
\]
Every neutral transition in $I$ has a real digit.
\item\label{it:domain-symmetry} \emph{Symmetry and strip condition.} $I$ is invariant under complex conjugation, \emph{strictly star-shaped} about zero and contained in $\{z:|\Re z|\le1/2\}$. Here strict star-shapedness means that $tz\in U$ for all $z\in I$ and $0\le t<1$.
\end{enumerate}
Under condition~\ref{it:domain-arithmetic}, the signs are locally constant off the zero sets of the nonzero forms. Hence $\partial I=\partial I'$ lies in their union. Cutting this Jordan curve at the intersections of distinct integral generalized circles in the union leaves finitely many arcs and segments, or a single circle. If $r_I<1$, then condition~\ref{it:domain-small} holds with $m=1$ and $\kappa=r_I^2$. Under~\ref{it:domain-symmetry}, the strip bound in~\ref{it:domain-gap} holds with $b_0=1/2$, and the inversion property follows from $1/z=\overline z/|z|^2$. To verify the last part of~\ref{it:domain-gap}, it suffices to check non-real digits $a$ with $|a|\le2$, since every neutral transition satisfies $|a|=|1/z-g_a(z)|\le2$. This part is automatic for $d\notin\mathcal E\cup\{15\}$, since every non-real digit then has modulus greater than two.

The standard domains fail both~\ref{it:domain-small} and~\ref{it:domain-gap} precisely when $d=15$ (Table~\ref{tab:standard-conditions}).

\begin{thm}\label{thm:lakein}\label{thm:general}
Assume that $(I,I')$ satisfies~\ref{it:domain-arithmetic} and at least one of~\ref{it:domain-small} and~\ref{it:domain-gap}. Then there exists a finite Markov partition of $I$.
\end{thm}

For any such partition $\Pcal$, Lemma~\ref{lem:range} shows that for every $a\in\Ocal_d$ and $Q\in\Pcal$, $T(O_a\cap Q)$ is the union of all cells $P\subseteq I'$ with $h_a(P)\subseteq Q$. For the partition constructed here, the images of $\partial I$ under successive branches $g_a$ within $I$ are also unions of cells (Corollary~\ref{cor:lakein}). Under~\ref{it:domain-arithmetic} and at least one of~\ref{it:domain-small} and~\ref{it:domain-gap}, each integral generalized circle has only finitely many such images, and only finitely many transforms of its defining Hermitian form occur for images meeting $I\setminus\Ocal_d$ (Propositions~\ref{prop:orbit} and~\ref{prop:graphconstruction}).

A partition $\Pcal$ refines a set if that set is a union of cells of $\Pcal$.

\begin{thm}\phantomsection\label{thm:cgdms-all}
\begin{enumerate}[label=\textup{(\roman*)},nosep]
\item Assume~\ref{it:domain-arithmetic} and either \ref{it:domain-small} or \ref{it:domain-gap} with $I\subseteq\overline B$. Then some finite compatible partition yields a maximal, finitely primitive CGDMS with $J_{\rm phys}=I\setminus K$. Its edges correspond to paths in the cell graph (Subsection~\ref{subsec:cell-graphs}). For each edge $e$ with digit word $\mathbf a$,
\[
 |\mathbf a|=m,\quad \sup_{X_{t(e)}}|\phi_e'|\le\kappa.
\]
Under~\ref{it:domain-small}, this holds for any $m,\kappa$ as in~\ref{it:domain-small}. Under~\ref{it:domain-gap} with $I\subseteq\overline B$, it holds for $m=2$ and some $\kappa\in(0,1)$. For either starting domain, every positive-area cylinder with word $\mathbf a$ admits a nonempty word $\mathbf b$ with $R_{\mathbf a\mathbf b}^\circ=U$.
\item Assume~\ref{it:domain-arithmetic}, \ref{it:domain-gap} and~\ref{it:domain-symmetry}, with $d\notin\mathcal E$. There exist $r_*\in(0,1)$ and a finite compatible partition refining $I\cap\{|z|=r_*\}$ such that the cell graph at radius $r_*$ defined in Subsection~\ref{subsec:cell-graphs} is a maximal CGDMS with inverse branches $h_a$, $a\in\Ocal_d\setminus\{0,\pm1\}$.
\end{enumerate}
In both cases the vertices are two-dimensional cells and $\dim_H(S\mathbin\triangle J_{\rm phys})\le1$.
\end{thm}

The extension of positive-area cylinders in Theorem~\ref{thm:cgdms-all}\textup{(i)} is related to~\cite[Lemma 3.6]{ENN23}.

\begin{thm}\label{thm:cgdms-dimension}
For each system constructed in Theorem~\ref{thm:cgdms-all} and every $t\ge0$, $Z_1(t)<\infty$ exactly when $t>1$. Moreover $P(1)=+\infty$, $0<P(t)<\infty$ for some $t>1$ (strong regularity), and $P$ has a unique zero $\delta\in(1,2]$. 
\begin{enumerate}[label=\textup{(\roman*)},nosep]
\item For the system obtained by grouping paths of length $m$ in the cell graph, $S$ is conull in $I'$ and $\dim_H S=\delta=2$.
\item For the cell graph at radius $r_*$, $\dim_H S\le\delta<2$ and $S$ has area zero.
\end{enumerate}
\end{thm}

For $d\equiv3\pmod4$, put $H=\sqrt d/2$. The polygons
\begin{equation}\label{eq:interpolation-domain}
 I_{d,k}=\{x+iy:|x|\le1/2,\ |y|\le H/2+k(1/4-|x|)\},
 \quad 0\le k\le1/\sqrt d,\quad k/\sqrt d\in\Q
\end{equation}
interpolate between $I_{d,0}=I_{d,R}$ and $I_{d,1/\sqrt d}=I_{d,H}$.

\begin{prop}\label{prop:variation}
\textup{(i)} Assume~\ref{it:domain-arithmetic} and at least one of~\ref{it:domain-small} and~\ref{it:domain-gap}. Let $F\subseteq K\cap I$ be finite and let $\mathcal C$ be a finite family of $K$-rational lines and integral generalized circles. There is a finite Markov partition $\Pcal$ such that
\[
 \{p\}\in\Pcal\quad(p\in F),\quad
 I\cap\Gamma=\bigcup_{\substack{P\in\Pcal\\P\subseteq\Gamma}}P
 \quad(\Gamma\in\mathcal C).
\]

\textup{(ii)} The polygons in~\eqref{eq:interpolation-domain} are translation fundamental domains. For every strict domain $I'$ given by a union of relatively open faces, there is a finite Markov partition for which all boundary images are unions of cells. For $d\ne15$, the refinements in \textup{(i)} are possible. For $d=15$ and every admissible $k$, the nonvertical sides may be subdivided at $x=0$, but no finite partition satisfying the inverse-branch condition~\eqref{eq:compatible} has $I_{15,k}\cap\{\Re z=1/4\}$ as a union of cells.

\textup{(iii)} Fix $d\notin\mathcal E$ and let $I_0$ be the Dirichlet--Voronoi domain. Write $\mathbf a_I(z)$ for the digit sequence of $z\in S_{\rm reg}(I)$. If $I$ is a standard domain or a polygon in~\eqref{eq:interpolation-domain}, then
\[
 S_{\rm reg}(I)=S_{\rm reg}(I_0),\quad
 \mathbf a_I(z)=\mathbf a_{I_0}(z)\quad(z\in S_{\rm reg}(I_0)).
\]
The same holds in case \textup{(i)} of Theorem~\ref{thm:main} when $d\notin\mathcal E$.

\textup{(iv)} Put $U_0=I_0^\circ$ and let $\delta_d$ be the pressure zero for $I_0$ in Theorem~\ref{thm:main}\textup{(ii)}. For every $I$ in \textup{(iii)},
\[
 \dim_H(S(I)\mathbin\triangle J_{U_0})\le1,\quad \dim_H S(I)=\dim_H J_{U_0}=\delta_d\in(1,2).
\]
\end{prop}

For the standard algorithms with $d\ne15$ and $I'$ a union of relatively open faces, Theorem~\ref{thm:nonzero-dynamics} gives explicit contraction rates and shows that every $P/Q\in K\cap I'$ with $P,Q\in\Ocal_d$ and $Q\ne0$ reaches zero or a two-cycle in $O(1+\log|Q|)$ steps.

To construct the partition in Theorem~\ref{thm:main} for $d\ne15$, we represent the lines and circles containing the boundary pieces by integral Hermitian forms. Each branch preserves the discriminant. At each step we retain only the part of the image in $I$. If it meets $I\setminus\Ocal_d$, the coefficients of the transformed form are bounded independently of the branch sequence. By integrality, only finitely many lines and circles can occur. Tracking the endpoints as well gives a partition that records the boundary images exactly.

In Theorem~\ref{thm:main}\textup{(i)}, we use the two-dimensional cells as vertices when $I\subseteq\overline B$. When $\overline B\subseteq I$, the regular survivors are precisely the initial points of infinite trajectories in $B$ with digits outside $\{0,\pm1\}$. Intersecting each vertex of the Dirichlet--Voronoi range graph with $B$ preserves its transitions and gives a common coding for all such domains. In \textup{(ii)}, we take connected components of open cylinder ranges as vertices. At $d=15$, certain pairs of digits give parabolic compositions of inverse branches. We recover uniform contraction by grouping digits into blocks of variable length. For a related construction in the setting of parabolic iterated function systems, see~\cite[Section 5]{MU00}.

\section*{Methodology}
The author investigated extensions beyond the standard domains and refined the hypotheses. ChatGPT and Codex (OpenAI, including GPT-6) contributed extensively to developing and checking the partition, coding and dimension proofs, reviewing the literature, drafting the manuscript and preparing the references and Figure~\ref{fig:boundary-orbits}. Formal proof software checked selected arguments, including the general partition construction. Verification requires no external code or data. The author takes full responsibility.

\section*{Acknowledgements}
The author thanks Professor Seonhee Lim for bringing this problem to his attention and for her guidance throughout this project. The author is supported by the National Research Foundation of Korea (NRF) under grant numbers RS-2025-00515082 and RS-2025-02293115.

\section{Finite Markov partitions}\label{sec:regular}\label{sec:arithmetic}
\subsection{Hermitian forms and admissible compositions}\label{subsec:forms}
Throughout the rest of the paper we write $\Ocal=\Ocal_d$. For $c=(A,b,C)\in\R\times\C\times\R$, put
\begin{equation}\label{eq:form}
F_c(z)=A|z|^2+2\Re(\overline b z)+C,\quad D(c)=|b|^2-AC.
\end{equation}
We call $c$ integral if $c\in\Z\times\Ocal\times\Z$. For $D(c)>0$, the zero set $\Gamma_c$ of $F_c$ is a \emph{generalized circle}.
If $A\ne0$, the center and radius of $\Gamma_c$ are, respectively,
\begin{equation}\label{eq:circle}
-\frac{b}{A},\quad \frac{\sqrt{D(c)}}{|A|}.
\end{equation}
For $A=0$ it is a line with normal vector $b\ne0$. An integral triple need not be primitive.

Every $K$-rational line admits a defining triple with $A=0$: for $u,v,w\in\Q$, $(u,v)\ne(0,0)$, choose $\ell\in\Z_{>0}$ such that
\[
\begin{gathered}
 b=\frac{\ell}{2}(u+i v/\sqrt d)\in\Ocal,\quad C=\ell w\in\Z,\\
 F_{(0,b,C)}(z)=\ell(ux+vt+w),\quad D(0,b,C)=|b|^2\in\Z_{>0}.
\end{gathered}
\]

For $a\in\Ocal$, recall that $g_a(z)=1/z-a$ and $h_a=g_a^{-1}$. Define
\begin{equation}\label{eq:action}
\Phi_a(c)=\big(C,\overline b+Ca,A+2\Re(ba)+C|a|^2\big).
\end{equation}
For a M\"obius map $g(w)=(pw+q)/(sw+t_0)$ with $|pt_0-qs|=1$, the coefficient of $|w|^2$ in $|p-sw|^2F_c(g^{-1}(w))$ is
\[
 A_g:=A|t_0|^2-2\Re(\overline b\,t_0\overline s)+C|s|^2.
\]
\begin{lem}\label{lem:invariance}\label{lem:bound}\label{lem:form-transport}
If $c$ is integral, so is $\Phi_a(c)$, and $D(\Phi_a(c))=D(c)$. Moreover,
\begin{equation}\label{eq:pullback}
 |z+a|^2 F_c(h_a(z))=F_{\Phi_a(c)}(z)\quad(z\ne-a).
\end{equation}
In particular, if $D(c)>0$, then on the Riemann sphere, with lines including $\infty$,
\[
 g_a(\Gamma_c)=\Gamma_{\Phi_a(c)}.
\]
For $D=D(c)>0$ and $r\ge0$,
\[
 |C|\le r^2|A|+2r\sqrt D\quad\text{if }\Gamma_c\cap\overline B(0,r)\ne\varnothing.
\]
For the same $c$ and every finite $z\in\Gamma_c$,
\[
\begin{aligned}
 A_g&=A|sz+t_0|^2-2\Re\big(\overline{Az+b}\,\overline s(sz+t_0)\big),\\
 |A_g|&\le |A|\,|sz+t_0|^2+2\sqrt D\,|s|\,|sz+t_0|.
\end{aligned}
\]
\end{lem}
\begin{proof}
Expanding the left side of~\eqref{eq:pullback} gives $A+2\Re(b(z+a))+C|z+a|^2$, hence~\eqref{eq:action}. Integrality follows since $2\Re(ba)$ and $|a|^2$ are the trace of $ba$ and the norm of $a$, respectively. Moreover,
\[
 |\overline b+Ca|^2-C(A+2\Re(ba)+C|a|^2)=|b|^2-AC.
\]
For $D(c)>0$, \eqref{eq:pullback} gives the image identity away from $-a$ and $\infty$. At these two points it follows from $g_a(\infty)=-a$, $F_{\Phi_a(c)}(-a)=A$, $g_a(0)=\infty$ and $F_c(0)=C$.
For finite $z\in\Gamma_c$, the identity $F_c(z)=0$ gives
\[
\begin{aligned}
 |Az+b|^2&=A F_c(z)+D=D,\\
 |C|&=\big|A|z|^2-2\Re(\overline{Az+b}\,z)\big|\\
 &\le |A||z|^2+2|z|\sqrt D\le r^2|A|+2r\sqrt D\quad (|z|\le r).
\end{aligned}
\]
Since $F_c(z)=0$, we have
\[
\begin{aligned}
 A_g&=A_g-|s|^2F_c(z)\\
 &=A|sz+t_0|^2-2\Re\big(\overline{Az+b}\,\overline s(sz+t_0)\big).
\end{aligned}
\]
The desired bound follows from $|Az+b|=\sqrt D$.
\end{proof}

An \emph{admissible path} in $I$ consists of $z_0,\ldots,z_n\in I$ and $a_1,\ldots,a_n\in\Ocal$ with
\[
 z_{j-1}\ne0,\quad z_j=g_{a_j}(z_{j-1})\quad(1\le j\le n).
\]
For integral $c$ with $D(c)>0$, Lemma~\ref{lem:invariance} gives
\[
 (g_{a_n}\circ\cdots\circ g_{a_1})(\Gamma_c)
 =\Gamma_{\Phi_{a_n}\cdots\Phi_{a_1}(c)}
 \quad(n\ge1).
\]

For an admissible path with $z_0=P_0/Q_0\in K$, where $P_0,Q_0\in\Ocal$ and $Q_0\ne0$, define
\begin{equation}\label{eq:rational-recurrence}
 (P_{j+1},Q_{j+1})=(Q_j-a_{j+1}P_j,P_j)\quad(0\le j<n).
\end{equation}
Then $z_j=P_j/Q_j$ for $0\le j\le n$ and $Q_{j+1}=z_jQ_j$ for $0\le j<n$. In particular,
\begin{equation}\label{eq:rational-denominator}
 |Q_n|=|Q_0|\prod_{j=0}^{n-1}|z_j|\ge1,
\end{equation}
since $Q_n$ is a nonzero lattice element.

For a generalized circle $\Gamma$ and a finite word $\mathbf a=(a_1,\ldots,a_n)$, write $g^{(j)}=g_{a_j}\circ\cdots\circ g_{a_1}$ and $g^{(0)}=\operatorname{id}$. The \emph{clipped image} of $\Gamma$ is
\begin{equation}\label{eq:trace}
L_{\mathbf a}(\Gamma)=g^{(n)}\left(\Gamma\cap\bigcap_{j=0}^n(g^{(j)})^{-1}(I)\right).
\end{equation}
For a compact subset of $\Gamma$, use the same definition with that subset in place of $\Gamma$.

Put $E=I\cap\Ocal$. This set is finite, and $U\cap E\subseteq\{0\}$ by uniqueness of the representative of zero in $I'$. Under~\ref{it:domain-small}, every nonzero $z\in E$ has $|z|=1$, so $1/z=\bar z\in\Ocal$. Hence
\begin{equation}\label{eq:lattice-invariance}
 g_a(E\setminus\{0\})\cap I\subseteq E\quad(a\in\Ocal).
\end{equation}

Write $\Phi_{\mathbf a}=\Phi_{a_n}\cdots\Phi_{a_1}$ and $\Phi_{\varnothing}=\operatorname{id}$. Define
\[
\begin{aligned}
 \mathcal O_I(c)&=\{\Phi_{\mathbf a}(c):L_{\mathbf a}(\Gamma_c)\ne\varnothing\},\\
 \mathcal O_I^*(c)&=\{\Phi_{\mathbf a}(c):L_{\mathbf a}(\Gamma_c)\cap(I\setminus E)\ne\varnothing\},
\end{aligned}
\]
where $\mathbf a$ ranges over all finite words in $\Ocal$, including the empty word.

To reduce a word, scan it from left to right and pair each unused zero with the next digit, if any. With $\tau_c(z)=z-c$, use
\[
 g_c\circ g_0=\tau_c,\quad \tau_c\circ g_a=g_{a+c},\quad
 \tau_c\circ\tau_b=\tau_{b+c}
\]
to combine translations and absorb them into preceding branches. Set aside any initial translation and any final unpaired $g_0$. Each remaining inversion starts at an original nonzero-digit step, hence at a point of modulus at most one under~\ref{it:domain-gap}.

For $D\in\Z_{>0}$ and $H>0$, put
\[
 \mathcal F_{D,H}=\{c=(A,b,C)\in\Z\times\Ocal\times\Z:D(c)=D,\ |A|,|C|\le H,\ \Gamma_c\cap I\ne\varnothing\}.
\]
For $0<r<1$, set $H_D=2r\sqrt D/(1-r^2)$.

\begin{prop}\phantomsection\label{prop:orbit}\label{prop:finite}
\begin{enumerate}[label=\textup{(\roman*)}]
\item If $I\subseteq\overline B(0,r)$ and $H\ge H_D$, then $\mathcal F_{D,H}$ is finite, contains every integral triple $c=(0,b,C)$ with $D(c)=D$ and $\Gamma_c\cap I\ne\varnothing$, and satisfies
\[
 c\in\mathcal F_{D,H},\quad \Gamma_{\Phi_a(c)}\cap I\ne\varnothing
 \quad\Longrightarrow\quad \Phi_a(c)\in\mathcal F_{D,H}\quad(a\in\Ocal).
\]
At $H=H_D$ each circle in the family has radius at least $(1-r^2)/(2r)$.
\item Assume~\ref{it:domain-arithmetic} and at least one of~\ref{it:domain-small} and~\ref{it:domain-gap}. For every integral $c=(A_0,b,C)$ with $D=D(c)>0$, the set $\mathcal O_I^*(c)$ is finite. Under~\ref{it:domain-gap}, $\mathcal O_I(c)$ is also finite, and there exists $\rho\in(b_0,1)$ such that for every $a\in\Ocal$,
\[
 z,g_a(z)\in I,\quad \rho\le |z|,|g_a(z)|\le1
 \quad\Longrightarrow\quad a\in\R.
\]
For every such $\rho$ and every word $\mathbf a$ with $L_{\mathbf a}(\Gamma_c)\ne\varnothing$, reduce each prefix of $\mathbf a$ separately. In each reduced form, the coefficient $A$ of $|z|^2$, computed before any final unpaired $\Phi_0$, satisfies
\[
 |A|\le \max\left\{|A_0|,\frac{\rho^2B_D+2\rho\sqrt D}{1-\rho^2}\right\}+B_D,\quad
 B_D=2\sqrt D\big(1+(\rho^2-b_0^2)^{-1/2}\big).
\]
\end{enumerate}
\end{prop}
\begin{proof}
(i) Finiteness follows from $|b|^2=D+AC\le D+H^2$. Let $(A',b',C')=\Phi_a(c)$ and suppose that $\Gamma_{\Phi_a(c)}\cap I\ne\varnothing$. By Lemma~\ref{lem:invariance},
\[
 D(\Phi_a(c))=D,\quad |A'|=|C|\le H,\quad |C'|\le r^2H+2r\sqrt D\le H.
\]
For $A=0$, Lemma~\ref{lem:invariance} gives $|C|\le2r\sqrt D$. For $A\ne0$, use the radius formula~\eqref{eq:circle}.

(ii) Assume~\ref{it:domain-small}. By~\eqref{eq:lattice-invariance}, an admissible path from $z_0\in\Gamma_c$ to $z_n\in I\setminus E$ avoids $E$ throughout. Put $(A_j,\beta_j,C_j)=\Phi_{(a_1,\ldots,a_j)}(c)$ for $0\le j\le n$. Lemma~\ref{lem:invariance} and~\ref{it:domain-small} give
\[
\begin{aligned}
 |A_{j+1}|&\le |z_j|^2|A_j|+2|z_j|\sqrt D\le |A_j|+2\sqrt D
 &&(0\le j<n),\\
 |A_{j+m}|&\le |A_j|\prod_{i=j}^{j+m-1}|z_i|^2+2m\sqrt D
 \le\kappa|A_j|+2m\sqrt D
 &&(0\le j\le n-m).
\end{aligned}
\]
Writing $j=km+\ell$ with $0\le\ell<m$ and taking $k$ steps of length $m$ followed by $\ell$ single steps, we obtain
\[
\begin{aligned}
 |A_j|&\le\kappa^k|A_0|+\frac{2m\sqrt D(1-\kappa^k)}{1-\kappa}+2\ell\sqrt D\\
 &\le\max\{|A_0|,2m\sqrt D/(1-\kappa)\}+2(m-1)\sqrt D.
\end{aligned}
\]
If $r_I<1$, take $r=r_I$ and $H=\max\{H_D,|A_0|,|C|\}$. Part (i) gives finiteness even under the weaker assumption that $g^{(j)}(\Gamma_c)\cap I\ne\varnothing$ for $0\le j\le n$.

Now assume~\ref{it:domain-gap}. If no such $\rho$ existed, for each $j\ge2$ we could choose $z_j,g_{a_j}(z_j)\in I$ with
\[
 a_j\notin\R,\quad 1-1/j\le |z_j|,|g_{a_j}(z_j)|\le1,\quad |a_j|\le |z_j|^{-1}+|g_{a_j}(z_j)|\le3.
\]
Passing to a subsequence, we may take $a_j$ constant and $z_j$ convergent. The limit is a neutral transition with a non-real digit, contradicting~\ref{it:domain-gap}.

Fix such a $\rho$ and put $\eta=\sqrt{\rho^2-b_0^2}$. A translation $\tau_t(z)=z-t$ with $t\in\Ocal$ preserves $A$ and $D$. Set aside any final unpaired $g_0$. In the reduced word, consider a maximal block $(a_1,\ldots,a_{\ell+1})$ starting at $z$ with
\[
 \rho<\bigl|(g_{a_j}\circ\cdots\circ g_{a_1})(z)\bigr|\le1\quad(0\le j\le\ell).
\]
The first $\ell$ digits are real, hence in $\Z$. Thus $g=g^{(\ell)}$ has matrix $\left(\begin{smallmatrix}p&q\\s&t_0\end{smallmatrix}\right)\in\operatorname{GL}(2,\Z)$, with $g=\operatorname{id}$ if $\ell=0$. We have
\[
 |\Im z|^2\ge\rho^2-b_0^2=\eta^2,\quad
 |s|\eta\le|\Im(sz+t_0)|\le |sz+t_0|=\prod_{j=0}^{\ell-1}\bigl|g^{(j)}(z)\bigr|\le1.
\]
Let $A$ be the leading coefficient at the start of the block. Applying Lemma~\ref{lem:invariance} first to $g$ and then to $g_{a_{\ell+1}}$ gives
\[
\begin{aligned}
 |A_g|&\le |A|\,|sz+t_0|^2+2\sqrt D\,|s|\,|sz+t_0|\le |A|+2\sqrt D/\eta,\\
 |A_{g_{a_{\ell+1}}\circ g}|&\le |A_g|+2\sqrt D\le |A|+B_D.
\end{aligned}
\]
Put $H_0=\max\{|A_0|,(\rho^2B_D+2\rho\sqrt D)/(1-\rho^2)\}$. For a step $z\mapsto g_a(z)$ with $|z|\le\rho$ and initial leading coefficient $A$,
\[
 |A|\le H_0+B_D\quad\Longrightarrow\quad
 |A_{g_a}|\le\rho^2(H_0+B_D)+2\rho\sqrt D\le H_0.
\]
Such steps separate the blocks, so induction gives $|A|\le H_0+B_D$ after reducing each prefix of the original word separately and before any final unpaired $\Phi_0$. Such a $\Phi_0$ replaces $A$ by $C$, bounded by Lemma~\ref{lem:invariance} since the preceding generalized circle meets $I$.

For $(A,b,C)\in\mathcal O_I^*(c)$ under~\ref{it:domain-small} or $(A,b,C)\in\mathcal O_I(c)$ under~\ref{it:domain-gap}, choose $z\in\Gamma_{(A,b,C)}\cap I$. Lemma~\ref{lem:bound} gives
\[
 |b|\le|Az+b|+|A||z|\le r_I|A|+\sqrt D,\quad
 |C|\le r_I^2|A|+2r_I\sqrt D.
\]
Discreteness of $\Z\times\Ocal\times\Z$ gives finiteness.
\end{proof}

\subsection{Construction of finite Markov partitions}
Let $I$ be a compact Jordan translation fundamental domain with $0\in I'$. Lemmas~\ref{lem:graph} and~\ref{lem:clipped-graph} give geometric criteria for constructing the partition. Proposition~\ref{prop:graphconstruction} verifies them under~\ref{it:domain-arithmetic} and either~\ref{it:domain-small} or~\ref{it:domain-gap}.

The \emph{support} of a nondegenerate circular arc or line segment is the unique generalized circle containing it. A circle is its own support. A graph $G\subseteq I$ with vertex set $V$ satisfies the \emph{branch conditions} if
\begin{equation}\label{eq:graphinvariant}
 g_a(G)\cap I\subseteq G,\quad g_a(V)\cap I\subseteq V\quad(a\in\Ocal),
\end{equation}
and $g_a$ maps the support of the edge containing $z$ onto that of the edge containing $g_a(z)$ whenever $z\in G\setminus V$ and $g_a(z)\in I\setminus V$.

We say that a partition $\Pcal$ of $I$ satisfies the \emph{inverse-branch condition} if, for every $a\in\Ocal$ and $P\in\Pcal$,
\begin{equation}\label{eq:compatible}
 h_a(P)\cap I=\varnothing\quad\text{or}\quad h_a(P)\subseteq Q\text{ for some }Q\in\Pcal.
\end{equation}

For Lemma~\ref{lem:graph}, let $\partial I\subseteq G\subseteq I$, where $G$ is a finite union of closed circular arcs, segments, circles and points. Let $V\subseteq G$ be a finite set containing $0$, all endpoints and isolated points, and all intersections of pieces on distinct supports. Starting with a closed subgraph $G_0$ of $G$ subdivided at $V$, define
\begin{equation}\label{eq:graphsaturation}
G_{n+1}=G_n\cup\bigcup_{a\in\Ocal}\big(g_a(G_n)\cap I\big).
\end{equation}
\begin{lem}\label{lem:graph}
Suppose $(G,V)$ satisfies the branch conditions and
\[
 \partial I\cup\{0\}\subseteq G_0,\quad G_0\cap U\ne\varnothing,\quad
 G_0\setminus\{p\}\text{ is path connected for every }p\in I.
\]
Then~\eqref{eq:graphsaturation} stabilizes at the one-skeleton of a finite cell structure $\Pcal$ satisfying~\eqref{eq:compatible}, with $G_0$ a union of cells and $\{0\}$ a cell.
\end{lem}
\begin{proof}
Subdivide $I$ into vertices, open edges of $G$ and complementary components. By~\eqref{eq:graphinvariant},
\[
 \begin{aligned}
 P\text{ a complementary component}&\ \Longrightarrow\ h_a(P)\cap G=\varnothing,\\
 P\text{ an open edge}&\ \Longrightarrow\ h_a(P)\cap V=\varnothing.
 \end{aligned}
\] In the second case suppose $h_a(P)$ meets an open edge $Q$. The branch conditions place both on the same generalized circle, so they agree locally wherever they meet. Since $\partial I\subseteq G$, the preimages in $P$ of the pieces of the subdivision and of the exterior of $I$ are relatively open. Connectedness gives~\eqref{eq:compatible}. For a singleton this is immediate. In particular, for any union $B$ of these pieces,
\[
 I\cap g_a(B)=\bigcup_{P:\,h_a(P)\subseteq B}P.
\]
Each $G_n$ is a union of pieces of this fixed subdivision. Each $g_a(G_n)\cap I$ in~\eqref{eq:graphsaturation} is also such a union and is compact by continuity on the sphere. Since the subdivision is finite and $G_n\subseteq G_{n+1}$, some $N$ satisfies
\[
 G_N=G_{N+1}=G_*,\quad g_a(G_*)\cap I\subseteq G_*.
\]
Together with~\eqref{eq:graphinvariant} for $V$, this gives invariance of $V\cap G_*$.

We prove by induction that $G_n\setminus\{p\}$ is path connected for every $p\in I$. This holds for $G_0$ by hypothesis. The induction hypothesis also gives path connectedness of $G_n$, by choosing the deleted point distinct from any two given points.
Fix $p\in I$. It suffices to join each point $x\in(g_a(G_n)\cap I^\circ)\setminus\{p\}$ to $\partial I\setminus\{p\}$. Choose a path $\gamma$ in $G_n$ from $h_a(x)$ to $0$ avoiding $h_a(p)$.
When $h_a(p)\in I$ this is possible by induction, since $h_a(x)\ne h_a(p)$ and $h_a(p)\ne0$; otherwise $h_a(p)$ lies outside $G_n$.
On the sphere, $\sigma=g_a\circ\gamma$ satisfies
\[
 \sigma(0)=x,\quad \sigma(1)=\infty,\quad p\notin\sigma([0,1]).
\]
At the first boundary contact $\tau=\min\{t\in[0,1]:\sigma(t)\in\partial I\}$ we have
\[
 \sigma([0,\tau])\subseteq G_{n+1}\setminus\{p\},\quad
 \sigma(\tau)\in\partial I\setminus\{p\}.
\] Thus each such $x$ is joined to $G_n\setminus\{p\}$ within $G_{n+1}\setminus\{p\}$. The latter is therefore path connected by induction.

Thus $G_*$ has no cut vertices or bridges. It contains $\partial I$ and a point of $U$, so it cannot consist of a single circular edge. A loop based at a single vertex would give a cut point; a vertex-free circle component would contradict connectedness. Subdivide each edge once. The resulting simple plane graph has at least three vertices and remains connected after deletion of any one vertex, so its facial boundaries are cycles by~\cite[Proposition 4.2.6]{Diestel2005}. These boundaries remain Jordan curves on removing the auxiliary vertices, even for two-edge faces. By the Jordan--Sch\"onflies theorem, the closures of the bounded faces are homeomorphic to closed disks, so the original vertices, edges and bounded faces form a regular CW complex on $I$. The same compatibility argument applies to $(G_*,V\cap G_*)$, since every open edge retains its support and both sets satisfy~\eqref{eq:graphinvariant}.
\end{proof}

Suppose $\partial I$ consists of finitely many circular arcs and segments. Cover $\partial I$ by finitely many pieces $L\subseteq I$, each with a specified generalized circle $\Gamma_L$. Each $L$ is a closed arc or segment on $\Gamma_L$, or $L=\Gamma_L\cap I$. For a finite word $\mathbf w=(a_1,\ldots,a_n)$ in $\Ocal$, write $g_{\mathbf w}=g_{a_n}\circ\cdots\circ g_{a_1}$ and $g_{\varnothing}=\operatorname{id}$. The clipped images of $L$ in~\eqref{eq:trace} satisfy
\[
 L_{\varnothing}=L,\quad L_{\mathbf w a}=I\cap g_a(L_{\mathbf w}),\quad a\in\Ocal.
\]
We record each $L_{\mathbf w}$ together with its \emph{transported support} $g_{\mathbf w}(\Gamma_L)$, even when $L_{\mathbf w}$ is a singleton. Put $G=\bigcup_{L,\mathbf w}L_{\mathbf w}$. For a finite set $E_0\subseteq I$, let $V$ consist of $E_0\cap G$ and the points outside $E_0$ common to two images with distinct transported supports.

\begin{lem}\label{lem:clipped-graph}
Suppose $g_a(E_0)\cap I\subseteq E_0$ for all $a\in\Ocal$ and $E_0$ contains the endpoints of each initial piece $L$ unless $L=\Gamma_L\cap I$. If the images meeting $I\setminus E_0$ have only finitely many transported supports, then the family of all $L_{\mathbf w}$ is finite and $(G,V)$ satisfies the branch conditions. Each $L_{\mathbf w}$ is a union of vertices and components of $G\setminus V$.
\end{lem}
\begin{proof}
Appending $a$ transforms the image and support by
\[
 (X,\Sigma)\longmapsto (I\cap g_a(X),g_a(\Sigma)).
\]
Thus $g_a(G)\cap I\subseteq G$. Since $g_a(E_0)\cap I\subseteq E_0$ and distinct supports remain distinct, $g_a(V)\cap I\subseteq V$. The finitely many supports of images meeting $I\setminus E_0$ meet pairwise in at most two points, so $V\setminus E_0$ and hence $V$ are finite.

For $x\in X\setminus V$ we have
\[
 x\in\operatorname{int}_{\Sigma}(I\cap\Sigma).
\]
Only $x\in\partial I$ needs proof. Every initial piece through $x$ has support $\Sigma$ since $x\notin V$. By finiteness and closedness of the cover, the Jordan curve $\partial I$ lies locally in $\Sigma$ and hence contains a subarc about $x$.

Each $X$ is compact by the recursion on the sphere. We prove by induction on the word length that
\[
 \partial_\Sigma X\subseteq V.
\]
If $L=\Gamma_L\cap I$, then $L\setminus V\subseteq\operatorname{int}_{\Gamma_L}L$ by the Jordan curve argument. Otherwise the endpoints of $L$ belong to $E_0\cap G$. For the induction step, put $Y=I\cap g_a(X)$. Then
\[
 y\in Y\setminus V\ \Longrightarrow\ h_a(y)\in X\setminus V
 \ \Longrightarrow\ h_a(y)\in\operatorname{int}_{\Sigma} X.
\]
Thus both $g_a(X)$ and $I$ contain a relative neighborhood of $y$ in $g_a(\Sigma)$, as required.

Thus $X\setminus V$ is a union of components of $\Sigma\setminus V$. Each support gives only finitely many choices for these components and for $X\cap V$. Images meeting $I\setminus E_0$ have finitely many possible supports, and the remaining images are subsets of the finite set $E_0$.

Near $x\in G\setminus V$, $G$ coincides with the common support $\Sigma$ since the closed images are finite in number. Thus $X\setminus V$ is clopen in $G\setminus V$. If $g_a(x)\in I\setminus V$, the edge there has support $g_a(\Sigma)$.
\end{proof}

\begin{prop}\label{prop:graphconstruction}
Assume~\ref{it:domain-arithmetic} and at least one of~\ref{it:domain-small} and~\ref{it:domain-gap}. Let $F\subseteq K\cap I$ be finite and let $\mathcal C$ be a finite family of integral generalized circles. Each $\Gamma\in\mathcal C$ has only finitely many clipped images. There is a finite cell structure $\Pcal$ on $I$ satisfying~\eqref{eq:compatible} such that
\[
 \{p\}\in\Pcal\quad(p\in F\cup\{0\}),\quad
 I\cap\Gamma=\bigcup_{\substack{P\in\Pcal,\ \dim P\le1\\P\subseteq\Gamma}}P
 \quad(\Gamma\in\mathcal C).
\]
\end{prop}
\begin{proof}
If $0\notin U$, add a point of $K\cap U$ to $F$ by density. Adjoin to $\mathcal C$ the supports of the arcs and segments forming $\partial I$, the coordinate axes and the horizontal and vertical lines through each point of $F$. These are integral by~\ref{it:domain-arithmetic} and Subsection~\ref{subsec:forms}. For each circle $\Gamma_{(A,b,C)}$ now present, add the vertical line through its center, $2A\Re z+2\Re b=0$, integral since $2\Re b$ is the trace of $b$. For the resulting family $\mathcal C'$,
\[
 G_0:=\bigcup_{\Gamma\in\mathcal C'}(I\cap\Gamma)
 \supseteq\partial I\cup\{0\},\quad G_0\cap U\ne\varnothing.
\]

Since $\partial I\setminus\{p\}$ is path connected for each $p\in I$, it suffices to join $x\in (G_0\cap U)\setminus\{p\}$ to $\partial I$ in $G_0\setminus\{p\}$. Choose $\Gamma\in\mathcal C'$ through $x$. If $\Gamma$ meets the exterior, follow it towards an exterior point, avoiding $p$, until it meets $\partial I$. Otherwise follow $\Gamma\setminus\{p\}$ to an endpoint of its vertical diameter distinct from $p$, then use the diameter line.

Take $E_0=E$ under~\ref{it:domain-small} and $E_0=\varnothing$ otherwise. Then $g_a(E_0)\cap I\subseteq E_0$ by~\eqref{eq:lattice-invariance} and $g_a(0)=\infty$. For $\Gamma_c\in\mathcal C'$, only finitely many supports $\Gamma_{\Phi_{\mathbf w}(c)}$ occur for images meeting $I\setminus E_0$ by Proposition~\ref{prop:orbit}\textup{(ii)}. Lemma~\ref{lem:clipped-graph} applied to $I\cap\Gamma_c$ gives finitely many clipped images and a graph $(G,V)$ satisfying the branch conditions.

The perpendicular lines give $F\cup\{0\}\subseteq V$. By Lemma~\ref{lem:clipped-graph}, each $I\cap\Gamma$ is a union of vertices and open edges. Lemma~\ref{lem:graph} preserves this subdivision of the closed subgraph $G_0$.
\end{proof}

\subsection{Cylinder ranges and boundary images}\label{subsec:images}

\begin{lem}\label{lem:range}
Let $\Pcal$ be a finite partition of $I$ satisfying~\eqref{eq:compatible}, with $I'$ a union of cells. For every $a\in\Ocal$ and every union $B$ of cells,
\[
 T(O_a\cap B)=I'\cap g_a(B)
 =\bigcup_{\substack{P\in\Pcal,\ P\subseteq I'\\h_a(P)\subseteq B}}P.
\]
For $A\in\{I,I'\}$, every finite word $\mathbf a$ and every $a\in\Ocal$,
\begin{equation}\label{eq:recurrence}
 R_{\varnothing}(A)=A,\quad R_{\mathbf a a}(A)=\{y\in I':h_a(y)\in R_{\mathbf a}(A)\}.
\end{equation}
Thus every cylinder range is a union of cells for either starting domain.
\end{lem}
\begin{proof}
For any $B\subseteq I$ and $a\in\Ocal$, including $a=0$,
\[
 T(O_a\cap B)=I'\cap g_a(B)=\{y\in I':h_a(y)\in B\}.
\]
Here $g_a(0)=h_a(-a)=\infty$. A final zero remainder is allowed but has no next digit.

If $B$ is a union of cells, then~\eqref{eq:compatible} gives
\[
 h_a(P)\cap B\ne\varnothing\ \Longrightarrow\ h_a(P)\subseteq B
 \quad(P\in\Pcal).
\]
Since $I'$ is also a union of cells, this proves the first assertion.

Separating the last digit gives $R_{\mathbf a a}(A)=T(O_a\cap R_{\mathbf a}(A))$, hence~\eqref{eq:recurrence}. Starting with $R_{\varnothing}(A)=A$, induction proves the claim for both choices of $A$.
\end{proof}

In the second case of~\eqref{eq:compatible}, the cells are disjoint, so $Q$ is unique. Continuity on the Riemann sphere gives
\[
 h_a(\overline P)\subseteq\overline Q\subseteq I,\quad
 -a\notin\overline P\quad\text{since }h_a(-a)=\infty.
\]
These are the compatibility conditions of~\cite[Definition 3.3]{KLL25} with our boundary convention. For the interiors of the ranges of positive-area cylinders, see~\cite[Theorem 3.4]{ENN23}.

Define the \emph{boundary images} by $B_{\varnothing}=\partial I$ and $B_{\mathbf a a}=I\cap g_a(B_{\mathbf a})$. If $\partial I$ is a union of cells, then so is each $B_{\mathbf a}$ by induction, since~\eqref{eq:compatible} gives
\[
 B_{\mathbf a a}=\bigcup_{\substack{P\in\Pcal\\ h_a(P)\subseteq B_{\mathbf a}}}P.
\]

\begin{proof}[Proof of Proposition~\ref{prop:variation}\textup{(i)} and Theorem~\ref{thm:lakein}]
Represent the $K$-rational lines in $\mathcal C$ by integral forms as in Subsection~\ref{subsec:forms}. Let $c=(A,b,C)$ range over the triples defining $I'$ in~\ref{it:domain-arithmetic}. Apply Proposition~\ref{prop:graphconstruction} to
\[
 F\cup\bigl(I\cap\{-b/A:A\ne0,\ D(c)=0\}\bigr),\quad
 \mathcal C\cup\{\Gamma_c:D(c)>0\}.
\]
At a zero of $F_c$ we have $|Az+b|^2=D(c)$. Thus for $D(c)\le0$ a nonconstant $F_c$ can vanish only if $D(c)=0$, $A\ne0$ and $z=-b/A\in K$. Hence every $I\cap F_c^{-1}(0)$ is a union of cells, including for constant forms. Each cell is connected, so every $F_c$ has constant sign on it. By~\ref{it:domain-arithmetic}, $I'$ is a union of cells.

Since $\{0\}\in\Pcal$ and~\eqref{eq:compatible} holds, $\Pcal$ is a finite Markov partition. This proves Proposition~\ref{prop:variation}\textup{(i)}. Taking $F=\mathcal C=\varnothing$ proves Theorem~\ref{thm:lakein}.
\end{proof}

\begin{cor}\label{cor:lakein}
Let $\Pcal$ be any partition constructed in Theorem~\ref{thm:main} or~\ref{thm:lakein}. As $\mathbf a$ ranges over all finite words, each of $R_{\mathbf a}(I)$, $R_{\mathbf a}(I')$ and $B_{\mathbf a}$ takes at most $2^{|\Pcal|}$ distinct values, all unions of cells of $\Pcal$.
The interiors of the cylinder ranges and the closures of these interiors also form finite families.
\end{cor}
\begin{proof}
Every construction uses Lemma~\ref{lem:graph}, in which $\partial I$ bounds the unbounded face and is a union of vertices and open edges. Apply Lemma~\ref{lem:range} and the recursion for $B_{\mathbf a}$. There are only $2^{|\Pcal|}$ unions of cells.
\end{proof}

\section{Conformal graph-directed Markov systems}\label{sec:cgdms}
For an edge $e$ with digit word $\mathbf a$, put $W=i(e)$ and $W'=t(e)$. Then
\[
 \phi_e:X_{W'}\to X_W,\quad
 \phi_e(c_{W'}+z)=c_W+h_{\mathbf a}(z)\quad(z\in\overline{W'}).
\]

\subsection{Inverse branches and open ranges}\label{subsec:inverse-branches}
For $|a|>r_I$ and $w\in I$ we have $h_a(w)-1/a=-w/(a(a+w))$. Hence, as $|a|\to\infty$,
\begin{equation}\label{eq:digit-derivative-cgdms}
 |h_a'(w)|=|w+a|^{-2}=|a|^{-2}(1+O_I(|a|^{-1})),\quad
 h_a(w)=1/a+O_I(|a|^{-2}),
\end{equation}
uniformly on $I$. In Lemmas~\ref{lem:branch-identities} and~\ref{lem:survivor-moduli}, write $D=\overline B(0,1)$.

For $s=\pm1$ we have
\begin{equation}\label{eq:unit-digit-strip}
 |g_s(z)|^2=1+\frac{1-2s\Re z}{|z|^2}>1\qquad(z\ne0,\ |\Re z|<1/2).
\end{equation}

\begin{lem}\phantomsection\label{lem:branch-identities}\label{lem:finite-step-distortion}
\begin{enumerate}[label=\textup{(\roman*)}]
\item For any M\"obius map $f$ and $x,y\in\C$ distinct from its pole,
\[
 |f(x)-f(y)|^2=|f'(x)|\,|f'(y)|\,|x-y|^2.
\]
\item For $|a|\ge2$, we have $h_a(D)\subseteq D$ and $|h_a'|\le1$ on $D$. If $w\in D$ and $|h_a'(w)|=1$, then $|a|=2$, $w=-a/2$ and $h_a(w)=\overline a/2$.
For $r>0$ and $B(c,r)\subseteq D$, the disk $h_a(B(c,r))$ has radius at most $r/(1+2r)$. Thus for $\mathbf a=(a_1,\ldots,a_n)$ with $|a_j|\ge2$ for every $j$,
\[
 \operatorname{diam}(h_{\mathbf a}(D))\le\frac{2}{2n+1}.
\]
\item Assume~\ref{it:domain-small} with parameters $m,\kappa$, or assume~\ref{it:domain-gap} with $I\subseteq\overline B$. In the second case take $m=2$. Then $g_0(U\setminus\{0\})\cap I=\varnothing$.
Let $z_0,\ldots,z_n=x$ and $z'_0,\ldots,z'_n=y$ be admissible paths in $U$ with the same word $\mathbf a$. Then, with some uniform $\kappa\in(0,1)$ in the second case,
\[
 |h_{\mathbf a}'(x)|\le\kappa^{\lfloor n/m\rfloor},\quad
 |h_{\mathbf a}(x)-h_{\mathbf a}(y)|\le\kappa^{\lfloor n/m\rfloor}|x-y|.
\]
Under~\ref{it:domain-small} the estimates also hold for paths in $I$ with $z_j,z'_j\notin\Ocal$ for $0\le j<n$.
\end{enumerate}
\end{lem}
\begin{proof}
(i) Clearing denominators gives $(f(x)-f(y))^2=f'(x)f'(y)(x-y)^2$. Take absolute values.

(ii) For $w\in D$,
\[
 |h_a'(w)|=|h_a(w)|^2=|w+a|^{-2}\le (|a|-|w|)^{-2}\le1.
\]
Equality throughout forces $|a|=2$ and $w=-a/2$, so $h_a(w)=2/a=\overline a/2$.
If $B(c,r)\subseteq D$, then $|a+c|\ge2-|c|\ge1+r$. Completing the square in $|1-(a+c)z|^2<r^2|z|^2$ shows that the radius $r'$ of $h_a(B(c,r))$ satisfies
\[
 r'=\frac{r}{|a+c|^2-r^2}\le\frac{r}{1+2r},\quad
 \frac1{r'}\ge\frac1r+2.
\]
Applying $h_{a_n},\ldots,h_{a_1}$ in turn to $B(0,1)$ gives a disk of radius at most $1/(1+2n)$. Taking closures gives the diameter bound since $h_{\mathbf a}$ is continuous on $D$.

(iii) For $z\in U\setminus\{0\}$ we have $|g_0(z)|=1/|z|>1$. Suppose first that \ref{it:domain-gap} holds and $I\subseteq\overline B$. Since $U\subseteq B$, by~\eqref{eq:unit-digit-strip} a step $z\mapsto w=g_a(z)$ in $U$ has $a\notin\{0,\pm1\}$. For $|a|>3$ we have $|z|<1/2$. For each of the finitely many $a\notin\{0,\pm1\}$ with $|a|\le3$, the set of pairs $(z,w)\in I^2$ with $z(w+a)=1$ is compact. If $|zw|=1$, the transition is neutral. Then~\ref{it:domain-gap} gives $a=\overline z-w\in\Z$ with $|a|\le1$, a contradiction. This proves $|zw|^2\le\kappa<1$ uniformly for steps in $U$.

Under~\ref{it:domain-small}, $0\in I'$ excludes nonzero lattice points from $U$, so the product bound holds on every block of $m$ steps in $U$ and on the stated paths in $I$. In either case the chain rule gives, for either path $(u_j)_{j=0}^n$,
\[
 |h_{\mathbf a}'(u_n)|=\prod_{j=1}^n |h_{a_j}'(u_j)|
 =\prod_{j=0}^{n-1}|u_j|^2\le\kappa^{\lfloor n/m\rfloor}.
\]
Here we use disjoint blocks of $m$ factors and bound the rest by one. Now apply (i) at $x$ and $y$.
\end{proof}

For $d\notin\mathcal E$, put $\mathcal L_d=\Ocal_d\setminus\{0,\pm1\}$.

\begin{lem}\label{lem:survivor-moduli}
Assume $d\notin\mathcal E$ and~\ref{it:domain-symmetry}. Then
\[
 z\in S_{\rm reg}(I),\quad j\ge0
 \quad\Longrightarrow\quad T^j(z)\in B,\quad [1/T^j(z)]\in\mathcal L_d.
\]
If, in addition, every neutral transition in $I$ has a real digit, there exists $r_0\in(0,1)$ such that for every $a\in\mathcal L_d$,
\[
 z\in(I\cap D)\setminus\{0\},\quad g_a(z)\in I\cap D
 \quad\Longrightarrow\quad |z|\le r_0.
\]
\end{lem}
\begin{proof}
Let $u=T^j(z)$ for $z\in S_{\rm reg}(I)$ and $j\ge0$. Then $u\in U\setminus\{0\}$ and $|\Re u|<1/2$. If $|u|\ge1$, condition~\ref{it:domain-symmetry} gives $1/u=\overline u/|u|^2\in U$, contradicting $[1/u]\ne0$. Thus every remainder lies in $B$, ruling out $[1/u]=\pm1$ by~\eqref{eq:unit-digit-strip}.

For $d\notin\mathcal E$, the lattice description gives $|a|\ge2$ for every $a\in\mathcal L_d$. For such an $a$, let $z,w\in I\cap D$ with $w=g_a(z)$. By Lemma~\ref{lem:branch-identities}\textup{(ii)},
\[
 |z|=1\quad\Longrightarrow\quad |h_a'(w)|=|z|^2=1
 \quad\Longrightarrow\quad |a|=2,\quad w=-a/2.
\]
This transition would be neutral, so the additional hypothesis forces $a=\pm2$, contrary to $|\Re w|\le1/2$.
For $|a|\ge3$ we have $|z|\le1/(|a|-1)\le1/2$. For the finitely many remaining digits, the compact sets $I\cap h_a(I\cap D)$ lie in the open unit disk. Hence a common $r_0\in[1/2,1)$ exists.
\end{proof}

For open sets $W\subseteq U$ and $a\in\Ocal$, put
\begin{equation}\label{eq:range-transition-cgdms}
 \begin{aligned}
 R(W,a)&=\{w\in U\setminus\{-a\}:h_a(w)\in W\},\\
 R(W,\varnothing)&=W,\quad R(W,\mathbf a a)=R(R(W,\mathbf a),a).
 \end{aligned}
\end{equation}

For $|\mathbf a|=n$ and $0\le j\le n$, $T^j$ agrees on $C_{\mathbf a}$ with a M\"obius map, so $T^j(C_{\mathbf a}^\circ)\subseteq U$. Conversely, if all these remainders lie in $U\subseteq I'$, continuity ensures the same digits throughout a neighborhood. Thus
\[
 C_{\mathbf a}^\circ=(C_{\mathbf a}\cap I')^\circ
 =\{z\in C_{\mathbf a}:T^j(z)\in U\text{ for }0\le j\le n\}.
\]
Since M\"obius maps preserve interiors, $T^n(C_{\mathbf a}^\circ)=R_{\mathbf a}^\circ$ for both starting domains. Separating the last step gives
\begin{equation}\label{eq:open-transition}
 R_{\varnothing}^\circ=U,\quad R_{\mathbf a a}^\circ=R(R_{\mathbf a}^\circ,a).
\end{equation}

\subsection{Cell graphs and finite primitivity}\label{subsec:cell-graphs}\label{subsec:finite-primitivity}
We use Lemma~\ref{lem:rational-extension}(i) to connect vertices. In the cell graph at radius $r_*$, we use part (ii) to find in each vertex a nonempty open set missed by all cylinder interiors of a common depth.

Let $\Sigma$ be an open sector at zero. By density choose $0\ne\xi\in K\cap\Sigma$. Take a positive integer $q$ with $q/\xi\in\Ocal_d$. For $a=kq/\xi$ with $k$ a positive integer, \eqref{eq:digit-derivative-cgdms} gives
\[
 h_a(w)=\frac{\xi}{kq}\bigl(1+O_I(|a|^{-1})\bigr)\quad(w\in I).
\]
Thus $h_a(I)\subseteq\Sigma$ for sufficiently large $k$.

\begin{lem}\label{lem:rational-extension}
Let $I$ be a Jordan translation fundamental domain satisfying~\ref{it:domain-arithmetic} with $0\in I'$. Let $W\subseteq U$ be nonempty and open.
\begin{enumerate}[label=\textup{(\roman*)}]
\item Under the hypotheses of Theorem~\ref{thm:cgdms-all}\textup{(i)}, $U$ contains an open sector with vertex at $0$, and there is a word $\mathbf b=(b_1,\ldots,b_\ell)\in\Ocal_d^\ell$ of length $\ell\ge1$ such that
\[
 h_{\mathbf b}(I)\subseteq W,\quad h_{(b_j,\ldots,b_\ell)}(I)\subseteq U\quad(1\le j\le\ell).
\]
\item Suppose $0<r_0<1$ and $W\subseteq B(0,r_0)$. Fix a set $\mathcal A\subseteq\Ocal_d$ of allowed digits and an open ball $B_0\subseteq U\setminus\overline B(0,r_0)$. There exist a nonempty open set $H\subseteq W$ and an integer $\ell\ge1$ such that for each $z\in H$ some $j\in\{1,\ldots,\ell\}$ satisfies
\[
 \begin{gathered}
 T^i(z)\in U\setminus\{0\}\quad(0\le i<j),\quad T^j(z)\in U,\\
 |T^j(z)|>r_0\quad\text{or}\quad [1/T^{j-1}(z)]\notin\mathcal A.
 \end{gathered}
\]
\end{enumerate}
\end{lem}
\begin{proof}
Choose $z=P/Q\in W\cap K$ with $P,Q\in\Ocal_d$ and $Q\ne0$. Starting with the empty word and an open sector $\Sigma_0\subseteq W$ with vertex $z$, we construct successive prefixes $\mathbf c=(c_1,\ldots,c_n)$ and nested open sectors $\Sigma_n$ with the same vertex. For $g^{(0)}=\operatorname{id}$ and $g^{(i)}=g_{c_i}\circ g^{(i-1)}$, we require
\[
 y\in\Sigma_n\ \Longrightarrow\
 \begin{cases}
 g^{(i)}(y)=T^i(y)\in U\setminus\{0\}&(0\le i<n),\\
 g^{(i)}(y)=T^i(y)\in U &(i=n).
 \end{cases}
\]
Stop if $g^{(n)}(z)=0$. In (ii) also stop if $n\ge1$ and either $c_n\notin\mathcal A$ or $|g^{(n)}(z)|>r_0$.

Otherwise $1/g^{(n)}$ is bounded near $z$ and its image there meets only finitely many lattice translates of $I$. By~\ref{it:domain-arithmetic} their boundaries consist of finitely many circular arcs and segments. Avoiding the tangent directions of their preimages at $z$ and shrinking the radius gives a sector $\Sigma_{n+1}\subseteq\Sigma_n$ missing all these preimages. By connectedness, for some $c_{n+1}\in\Ocal_d$,
\[
 \{1/g^{(n)}(y):y\in\Sigma_{n+1}\}\subseteq c_{n+1}+U.
\]
Since $U\subseteq I'$, the next digit throughout $\Sigma_{n+1}$ is $c_{n+1}$.

By continuity $g^{(i)}(z)\in I$ for $0\le i\le n$, and the stopping rule gives $g^{(i)}(z)\ne0$ for $i<n$. Thus~\eqref{eq:rational-denominator} gives the equality in
\[
 1\le |Q_n|=|Q|\prod_{i=0}^{n-1}|g^{(i)}(z)|
 \le |Q|\begin{cases}
 \kappa^{\lfloor n/m\rfloor/2}&\text{in (i)},\\
 r_0^n&\text{in (ii)}.
 \end{cases}
\]
In (i), apply Lemma~\ref{lem:branch-identities}(iii) along the path starting at $y\in\Sigma_n$ and let $y\to z$ within $\Sigma_n$. The limiting path may meet the boundary. In (ii), $|g^{(i)}(z)|\le r_0$ for $i<n$. Thus $|Q_n|\ge1$ forces termination.

If $c_n\notin\mathcal A$ or $|g^{(n)}(z)|>r_0$ at a step $n\ge1$ in (ii), take $H=\Sigma_n$ and $j=\ell=n$, shrinking $\Sigma_n$ by continuity in the latter case. Otherwise $g^{(n)}(z)=0$, with $n=0$ allowed. Since $g^{(n)}$ is conformal at $z$, its linear term gives an open sector $\Sigma\subseteq g^{(n)}(\Sigma_n)\subseteq U$ with vertex at $0$.

Choose $a\in\Ocal_d\setminus\{0\}$ with $h_a(I)\subseteq\Sigma$ using~\eqref{eq:digit-derivative-cgdms}. Put $\mathbf b=\mathbf c a$ and $\ell=n+1$. Then
\[
 h_{\mathbf b}(I)\subseteq\Sigma_n\subseteq W,\quad
 h_{(b_j,\ldots,b_\ell)}(I)=g^{(j-1)}(h_{\mathbf b}(I))\subseteq U
 \quad(1\le j\le\ell).
\]
This proves (i). In (ii), $H=h_{\mathbf b}(B_0)$ is nonempty and open. Since $B_0\subseteq U$, every $y\in H$ follows $\mathbf b$ with $T^i(y)\in U\setminus\{0\}$ for $0\le i<\ell$ and $T^\ell(y)\in B_0$. Thus $j=\ell$ suffices.
\end{proof}

In a maximal system any path from $t(e)$ to $i(f)$ connects $e$ to $f$. With finitely many vertices, paths of a common positive length between all ordered vertex pairs thus suffice for finite primitivity. Given a loop $e_*$ at $W_*$ and paths $\alpha_W:W\to W_*$ and $\beta_Q:W_*\to Q$ for all $W,Q$, we have
\begin{equation}\label{eq:loop-padding}
 \alpha_W\,e_*^{\,n-|\alpha_W|-|\beta_Q|}\,\beta_Q:W\longrightarrow Q
 \quad\Bigl(n\ge\max_{W,Q}(|\alpha_W|+|\beta_Q|)\Bigr).
\end{equation}

In the graphs below the boundaries of the finitely many vertex domains, as well as $\partial I$, lie in finite unions of circular arcs, segments and points. Let $F_0$ be the union of these boundaries and $\{0\}$ in the original coordinates. For cell graphs include all cell boundaries, even for cells omitted from the graph. Put
\[
 F=\C\cap\bigcup_{\mathbf a}h_{\mathbf a}(F_0),
\]
where $\mathbf a$ runs over all finite digit words, including the empty word. Thus $F$ lies in a countable union of generalized circles and points and $\dim_H F\le1$.

\noindent\emph{Cell graphs.} A finite cell structure $\Pcal$ on $I$ is \emph{compatible} if it satisfies~\eqref{eq:compatible}. Its \emph{cell graph} has all two-dimensional cells as vertices, with
\[
 P\xrightarrow{a}Q\quad\Longleftrightarrow\quad a\in\Ocal_d\setminus\{0\}\ \text{ and }\ h_a(Q)\subseteq P.
\]
If $\Pcal$ refines $I\cap\{|z|=r\}$, the \emph{cell graph at radius $r$} retains precisely the vertices $P$ with $P\subseteq B(0,r)$ and the edges between them with $a\notin\{0,\pm1\}$. This includes vertices with no outgoing edges. In both graphs $Z_n(t)$ counts paths even without infinite continuation.

For a path $P\xrightarrow{\mathbf a}Q$, the cylinder interior in the original coordinates is
\[
 \bigl(h_{\mathbf a}(\overline Q)\bigr)^\circ=h_{\mathbf a}(Q).
\]
Indeed, $Q=(\overline Q)^\circ$ and boundedness of $h_{\mathbf a}(Q)\subseteq P$ excludes poles on $\overline Q$. These interiors are disjoint at each depth. Each point determines its digits since $h_a(Q)\subseteq O_a$ for every edge $P\xrightarrow{a}Q$ by $Q\subseteq I'$. For a fixed word, distinct terminal cells have disjoint images by injectivity, and the terminal cell determines the path by~\eqref{eq:compatible}.

\begin{lem}\label{lem:raw-cell-graph}
Let $I$ be a Jordan translation fundamental domain satisfying~\ref{it:domain-arithmetic} with $0\in I'$.
\begin{enumerate}[label=\textup{(\roman*)}]
\item Under the hypotheses of Theorem~\ref{thm:cgdms-all}\textup{(i)}, some finite compatible partition gives a maximal, finitely primitive cell graph. For every sufficiently large $n$, a finite family of paths of length $n$ connects all ordered vertex pairs. At each positive depth the cylinder interiors partition a conull subset of $I$.
\item Assume~\ref{it:domain-gap} and~\ref{it:domain-symmetry} with $d\notin\mathcal E$. Take $r_0\in(0,1)$ as in Lemma~\ref{lem:survivor-moduli}, so $S_{\rm reg}(I)\subseteq\overline B(0,r_0)$. For every rational $r_*\in(r_0,1)$ there is a finite compatible partition refining $I\cap\{|z|=r_*\}$ such that every regular survivor avoiding the cell boundaries throughout its orbit determines an infinite path in the cell graph at radius $r_*$. Cylinder interiors at each depth are pairwise disjoint. For some $N\ge1$, each vertex $P$ contains a nonempty open set $H_P$ such that
\[
 \begin{aligned}
 \sup_{w\in\overline Q}|h_a'(w)|&\le r_*^2 &&(P\xrightarrow{a}Q),\\
 H_P\cap h_{\mathbf a}(Q)&=\varnothing &&(P\xrightarrow{\mathbf a}Q,\ |\mathbf a|=N).
 \end{aligned}
\]
\end{enumerate}
\end{lem}
\begin{proof}
(i) To construct $\Pcal$, apply Proposition~\ref{prop:graphconstruction} to the isolated zeros in $I$ and generalized circles defined by the forms in~\ref{it:domain-arithmetic}. For each two-dimensional cell $P$, choose $\mathbf b_P=(b_1,\ldots,b_\ell)$ by Lemma~\ref{lem:rational-extension}(i) with $W=P$. Given any two-dimensional cell $Q$, set $Q_\ell=Q$ and proceed backwards for $j=\ell,\ldots,1$. By induction and the choice of $\mathbf b_P$,
\[
 \varnothing\ne h_{(b_j,\ldots,b_\ell)}(Q)\subseteq h_{b_j}(Q_j)\cap U.
\]
By~\eqref{eq:compatible}, a cell $Q_{j-1}$ contains the open set $h_{b_j}(Q_j)$ and hence has dimension two. Lemma~\ref{lem:branch-identities}(iii) excludes $b_j=0$, and $h_{\mathbf b_P}(Q)\subseteq P$ forces $Q_0=P$. Thus $P\xrightarrow{\mathbf b_P}Q$ for every such $Q$.

Shrink the sector in Lemma~\ref{lem:rational-extension}(i) to avoid the boundary tangents at zero. It then lies in one cell $C$. By~\eqref{eq:digit-derivative-cgdms} choose $a\ne0$ with $h_a(I)$ in the sector. Apply~\eqref{eq:loop-padding} to $P\xrightarrow{\mathbf b_P}C\xrightarrow{a}C\xrightarrow{\mathbf b_C}Q$ to obtain finite primitivity and all lengths $n\ge\max_P|\mathbf b_P|+|\mathbf b_C|$.

For $z\in I\setminus F$, every remainder avoids zero and the cell boundaries. Lemma~\ref{lem:branch-identities}(iii) excludes zero digits, so~\eqref{eq:compatible} gives a unique path. Since $\dim_H F\le1$, the disjoint cylinder interiors cover $I$ up to a null set at each positive depth.

(ii) Fix a rational $r_*\in(r_0,1)$. For $z\in S_{\rm reg}(I)$, Lemma~\ref{lem:survivor-moduli} gives
\[
 |T^j(z)|\le r_0<r_*,\quad [1/T^j(z)]\in\mathcal L_d\quad(j\ge0).
\]
The circle $|z|=r_*$ is integral, so Proposition~\ref{prop:variation}(i) gives a partition refining $I\cap\{|z|=r_*\}$. If the orbit avoids the cell boundaries, each cell it visits lies in $B(0,r_*)$, and~\eqref{eq:compatible} gives an edge between consecutive cells. For each edge $P\xrightarrow{a}Q$,
\[
 h_a(\overline Q)\subseteq\overline P\subseteq\overline B(0,r_*),
 \quad |h_a'(w)|=|h_a(w)|^2\le r_*^2\quad(w\in\overline Q).
\]

To see that $U\setminus\overline B(0,r_*)$ contains an open ball, choose
\[
 v=\begin{cases}
 i\sqrt d/2,&d\equiv1,2\pmod4,\\
 i(d+1)/(4\sqrt d),&d\equiv3\pmod4.
 \end{cases}
\]
Then $\operatorname{dist}(v,\Ocal)=|v|>1$. Indeed, in the first case $d\ge5$ and $v$ lies halfway between consecutive horizontal rows. In the second case $d\ge15$ and the nearest points in the two adjacent rows are $0,\omega_d,\omega_d-1$, all at distance $|v|$. Since $I=\overline U$ meets $v+\Ocal$, we have $r_I>1$. Choose an open ball $B_0\subseteq U\setminus\overline B(0,r_*)$. Apply Lemma~\ref{lem:rational-extension}(ii) to each vertex $P$ with radius $r_*$ and $\mathcal A=\mathcal L_d$ to obtain $H_P,\ell_P$. Put $N=\max_P\ell_P$. For $P\xrightarrow{\mathbf a}Q$ with $|\mathbf a|=N$,
\[
 z\in h_{\mathbf a}(Q)\ \Longrightarrow\
 |T^j(z)|<r_*,\quad [1/T^{j-1}(z)]=a_j\in\mathcal L_d
 \quad(1\le j\le N).
\]
Neither alternative of Lemma~\ref{lem:rational-extension}(ii) holds by time $\ell_P$, so $z\notin H_P$.
\end{proof}

For Theorem~\ref{thm:cgdms-all}(i), group paths of length $m$ in Lemma~\ref{lem:raw-cell-graph}(i) into single edges. For Theorem~\ref{thm:cgdms-all}(ii), use the graph at radius $r_*$ in Lemma~\ref{lem:raw-cell-graph}(ii).

\subsection{Conformal coding}\label{subsec:cgdms-coding}\label{subsec:general-domain-cgdms}
For compact $X\subset\C$ and $r>0$, write $X^r=\{z:\operatorname{dist}(z,X)<r\}$. In Lemma~\ref{lem:conformal-extension}, let the finitely many vertex sets $X_v$ be closures of bounded plane domains and put $D=\max_v\operatorname{diam}X_v$. For each edge $e$, let $p_e$ denote the pole of the M\"obius map $\phi_e$.
\begin{lem}\label{lem:conformal-extension}
Suppose there are $\lambda<1$ and $\delta_0>0$ such that for every edge $e$, with $X=X_{t(e)}$ and $Y=X_{i(e)}$,
\[
 \phi_e(X)\subseteq Y,\quad \sup_X|\phi_e'|\le\lambda,\quad
 p_e\ne\infty\ \Longrightarrow\ \operatorname{dist}(p_e,X)\ge\delta_0.
\]
Then there exist $\varepsilon>0$, $q<1$ and $C<\infty$ such that each $\phi_e:X^\varepsilon\to Y^\varepsilon$ is conformal and $q$-Lipschitz, with
\[
 \left|\frac{|\phi_e'(x)|}{|\phi_e'(y)|}-1\right|\le C|x-y|
 \quad(x,y\in\overline{X^{\varepsilon/2}}).
\]
For any admissible word $\mathbf e$, put $f=\phi_{\mathbf e}$ and $X=X_{t(\mathbf e)}$. Then for all $x,y\in X$ and $s>0$,
\[
 \frac{\sup_X|f'|}{\inf_X|f'|}\le(1+D/\varepsilon)^2,\quad
 s\big|\log|f'(x)|-\log|f'(y)|\big|\le\frac{2s}{\varepsilon}|x-y|.
\]
\end{lem}
\begin{proof}
Choose $0<\varepsilon<\delta_0$ so that $q=\lambda(1-\varepsilon/\delta_0)^{-2}<1$. For $z\in X^\varepsilon$, take a nearest point $x\in X$. If $p_e\ne\infty$, then $|z-p_e|\ge(1-\varepsilon/\delta_0)|x-p_e|$, so
\[
 |\phi_e'(z)|=|\phi_e'(x)|\frac{|x-p_e|^2}{|z-p_e|^2}\le q.
\]
For affine maps the derivative is constant. By Lemma~\ref{lem:branch-identities}\textup{(i)}, $\phi_e$ is $q$-Lipschitz on $X^\varepsilon$. Thus
\[
 \operatorname{dist}(\phi_e(z),Y)\le|\phi_e(z)-\phi_e(x)|
 \le q\operatorname{dist}(z,X)<\varepsilon.
\]

Composing these extensions shows that $f=\phi_{\mathbf e}$ has no pole in $X^\varepsilon$ for $X=X_{t(\mathbf e)}$. If $f$ has a finite pole $p$, then
\[
 \sqrt{\frac{|f'(x)|}{|f'(y)|}}=\frac{|y-p|}{|x-p|}
 \le 1+\frac{|x-y|}{\varepsilon}\quad(x,y\in X).
\]
Use $|x-y|\le D$ for the distortion bound, and take logarithms in both orders with $\log(1+t)\le t$ for the logarithmic estimate. Both are immediate for affine $f$.

For a single edge $e$, take $X=X_{t(e)}$ and $x,y\in\overline{X^{\varepsilon/2}}$. Each point is at least $\varepsilon/2$ from any finite pole of $\phi_e$, and $|x-y|\le D+\varepsilon$. Bounding the derivative ratio in both orders gives
\[
 \left|\frac{|\phi_e'(x)|}{|\phi_e'(y)|}-1\right|
 \le\left(1+\frac{2|x-y|}{\varepsilon}\right)^2-1
 \le\frac4\varepsilon\left(2+\frac D\varepsilon\right)|x-y|.
\]
This verifies the analytic extension and distortion conditions of~\cite[Definition~19.3.1]{URM22}.
\end{proof}

For both cell graphs and range graphs, set $A_{ef}=1$ if and only if $t(e)=i(f)$. Suppose the edge words are prefix-free (no word properly extends another), and distinct edges with the same source and word have disjoint terminal domains. Suppose also that for $e:P\xrightarrow{\mathbf a}Q$ all inverse steps from $w\in Q$ stay in $U$, with $h_{\mathbf a}(w)\in P$. Then
\[
 \phi_e(c_Q+Q)=c_P+h_{\mathbf a}(Q)\subseteq c_P+(P\cap C_{\mathbf a}).
\]
Since $P$ is bounded, $h_{\mathbf a}$ has no pole on $\overline Q$ and $\phi_e(X_Q)\subseteq X_P$.

From a fixed source, distinct words give disjoint cylinders by prefix-freeness. For a fixed word, injectivity gives disjoint open images of the terminal domains. These images are dense in the respective $\phi_e(X_Q^\circ)$, which are open and hence disjoint. Distinct sources have disjoint translates. This proves the open set condition.

In any such CGDMS using only nonzero digits, let $z\in J_{\rm phys}\setminus F$. For any nonempty prefix of a path coding $z$, with word $\mathbf a$ and terminal vertex $Q$,
\[
 z\in h_{\mathbf a}(\overline Q)\setminus F
 \subseteq h_{\mathbf a}(Q)\subseteq C_{\mathbf a},
\]
since $h_{\mathbf a}(\partial Q)\subseteq F$. Thus $z\in U$ has arbitrarily long prefixes of nonzero digits, giving $J_{\rm phys}\setminus F\subseteq S$ without primitivity.

\begin{proof}[Proof of Theorem~\ref{thm:cgdms-all}]
Both cell graphs have fixed word length, disjoint terminal cells for distinct edges with the same word, and inverse steps in $U$. Hence the open set condition holds and $J_{\rm phys}\setminus F\subseteq S$. In \textup{(ii)}, Lemma~\ref{lem:raw-cell-graph}(ii) gives
\[
 p_e=c_Q-a,\quad |\phi_e'(c_Q+w)|=|a+w|^{-2}\le r_*^2\qquad(w\in\overline Q).
\]
Hence Lemma~\ref{lem:conformal-extension} applies with $\lambda=r_*^2$ and $\delta_0=1/r_*$.

In \textup{(i)}, each inverse step between open cells lands in $U\setminus\{0\}$. By Lemma~\ref{lem:finite-step-distortion}\textup{(iii)} and continuity,
\[
 \sup_{\overline Q}|h_a'|\le1\quad(P\xrightarrow{a}Q),\quad
 \sup_{\overline Q}|h_{\mathbf a}'|\le\kappa\quad(P\xrightarrow{\mathbf a}Q,\ |\mathbf a|=m).
\]
For $P\xrightarrow{a}Q$ and $w\in\overline Q$, we have $|a+w|\ge1$. Hence
\[
 |h_a(v)-h_a(w)|=\frac{|v-w|}{|a+v||a+w|}
 \le 2|v-w|\quad(|v-w|<1/2).
\]
Along a path of length $m$ ending at $Q$, the inverse images of $w$ stay in the corresponding cell closures. If $|v-w|<2^{-m-2}$, induction on the length $j$ of a suffix $\mathbf b$ gives
\[
 |h_{\mathbf b}(v)-h_{\mathbf b}(w)|\le 2^j|v-w|<2^{j-m-2}\le1/4
 \quad(1\le j\le m).
\]
Thus the map for the full path has no pole in $(\overline Q)^{2^{-m-2}}$. In \textup{(i)} we may take $\lambda=\kappa$ and $\delta_0=2^{-m-2}$. Lemma~\ref{lem:conformal-extension} now gives a maximal CGDMS in each case.

Every $z\in S\setminus F$ is regular since its orbit avoids $F_0$. In \textup{(i)}, group the path from~\eqref{eq:compatible} into segments of length $m$. In \textup{(ii)}, $|T^j(z)|\le r_0<r_*$ for all $j\ge0$, so Lemma~\ref{lem:raw-cell-graph}(ii) gives a path at radius $r_*$. In either case the path codes $z$ by contraction.

Together with $J_{\rm phys}\setminus F\subseteq S$ this gives
\[
 S\mathbin\triangle J_{\rm phys}\subseteq F,\quad
 \dim_H(S\mathbin\triangle J_{\rm phys})\le\dim_H F\le1.
\]

This proves \textup{(ii)}. For \textup{(i)}, Lemma~\ref{lem:raw-cell-graph}(i) connects all ordered vertex pairs in $mn$ steps for every sufficiently large $n$. Grouping $m$ consecutive edges at a time proves finite primitivity.

We claim that $J_P-c_P=\overline P\setminus K$ for every two-dimensional cell $P$. For $z_0\in J_P-c_P$, expand a path coding $z_0$ into individual steps. Since each inverse branch maps the closure of the terminal cell into the closure of the initial cell, we obtain
\[
 W_0=P,\quad W_{j-1}\xrightarrow{a_j}W_j,\quad
 z_{j-1}=h_{a_j}(z_j)\ne0,\quad z_j\in\overline{W_j}\quad(j\ge1).
\]
If $z_0\in K$, apply~\eqref{eq:rational-denominator} to the denominators in~\eqref{eq:rational-recurrence}. The chain rule and the bound $\kappa$ give
\[
 1\le |Q_{mn}|^2=|Q_0|^2\prod_{j=0}^{mn-1}|z_j|^2
 =|Q_0|^2\bigl|h_{(a_1,\ldots,a_{mn})}'(z_{mn})\bigr|
 \le |Q_0|^2\kappa^n\longrightarrow0,
\]
a contradiction.

Conversely, fix $z\in\overline P\setminus K$. By Lemma~\ref{lem:raw-cell-graph}(i) at depth one, the sets $h_a(R)$ with $P\xrightarrow{a}R$ cover almost all of $P$. Only finitely many meet $B(z,|z|/2)$, since there are finitely many cells and
\[
 x\in h_a(R)\cap B(z,|z|/2)
 \quad\Longrightarrow\quad |a|=|1/x-g_a(x)|\le 2/|z|+1.
\]
By density and finiteness, $z\in h_a(\overline R)$ for some such edge, and $g_a(z)\in\overline R\setminus K$ since $a\in K$. Repeating this step gives a path $P=W_0\xrightarrow{a_1}W_1\xrightarrow{a_2}\cdots$ with $z\in h_{(a_1,\ldots,a_{mn})}(\overline{W_{mn}})$ for every $n\ge1$. Grouping the edges $m$ at a time yields $z\in J_P-c_P$. Taking the union over $P$ gives $J_{\rm phys}=I\setminus K$ since the two-dimensional cell closures cover $I$.

Let $C_{\mathbf a}\cap A$ have positive area, $A\in\{I,I'\}$. By Lemma~\ref{lem:range}, $R_{\mathbf a}(A)$ is a union of cells. Since $C_{\mathbf a}\cap A=h_{\mathbf a}(R_{\mathbf a}(A))$ and M\"obius images of lower-dimensional cells are null, $R_{\mathbf a}^\circ\ne\varnothing$. Apply Lemma~\ref{lem:rational-extension}(i) with $W=R_{\mathbf a}^\circ$. For the resulting $\mathbf b=(b_1,\ldots,b_\ell)$, induction using $h_{(b_j,\ldots,b_\ell)}(I)\subseteq U$ and~\eqref{eq:open-transition} gives
\[
 h_{(b_{j+1},\ldots,b_\ell)}(U)\subseteq R_{\mathbf a b_1\cdots b_j}^\circ
 \quad(0\le j\le\ell).
\]
At $j=\ell$ the suffix is empty, so $R_{\mathbf a\mathbf b}^\circ=U$.
\end{proof}

\subsection{Coding by open ranges}\label{subsec:range-graphs}
Let $\mathcal A$ be a prefix-free family of nonempty words of nonzero digits. Starting at $U$, draw
\[
 W\xrightarrow{\mathbf a}Q
 \quad\Longleftrightarrow\quad
 \mathbf a\in\mathcal A,\quad Q\text{ is a connected component of }R(W,\mathbf a).
\]
Use all vertices reached in this way, including $U$, and identify equal domains. Open ranges may overlap. Nevertheless, if $W$ runs over the components of $R_{\mathbf b}^\circ$, then
\[
 R_{\mathbf b\mathbf a}^\circ=\bigsqcup_W R(W,\mathbf a)
\]
by~\eqref{eq:open-transition} and uniqueness of the inverse image under a fixed word. Thus the vertices of this \emph{range graph} are components of open cylinder ranges at the ends of words in $\mathcal A$, together with $U$.

\begin{lem}\label{lem:range-coding}
Suppose the range graph has finitely many vertices with boundaries contained in finite unions of circular arcs, segments and points. Assume every regular survivor has a digit sequence that is an infinite concatenation of words in $\mathcal A$. Assume the derivative and pole bounds in the hypotheses of Lemma~\ref{lem:conformal-extension}.
\begin{enumerate}[label=\textup{(\roman*)}]
\item The range graph defines a maximal CGDMS and
\[
 S\mathbin\triangle J_U\subseteq F,\quad \dim_H F\le1,\quad \dim_H J_U=\dim_H J.
\]
\item Suppose also that $O_0$ contains a nonempty open set $D_0\subseteq U$ and each vertex has a one-digit edge $W\xrightarrow{a_W}U$. Then each $W$ contains a nonempty open set $H_W$ such that
\[
 H_W\cap\bigl(h_{\mathbf a\mathbf b}(\overline{W''})\bigr)^\circ=\varnothing
 \quad\bigl(W\xrightarrow{\mathbf a}W'\xrightarrow{\mathbf b}W''\bigr).
\]
\end{enumerate}
\end{lem}
\begin{proof}
(i) Terminal domains for the same source and word are distinct components, so Subsection~\ref{subsec:cgdms-coding} and Lemma~\ref{lem:conformal-extension} give a maximal CGDMS with $J_U\setminus F\subseteq J_{\rm phys}\setminus F\subseteq S$, since $c_U=0$.

Conversely, $z\in S\setminus F$ is regular. Read its digits one word of $\mathcal A$ at a time. Starting at $U$, at each step take the component of $R(W,\mathbf a)$ containing the new remainder. This gives a path coding $z$ by contraction.

For each vertex $W$, choose a path from $U$ to $W$. Its composition $f$ maps $J_W$ into $J_U$ and has no pole on $X_W$. By compactness and Lemma~\ref{lem:branch-identities}\textup{(i)}, $f$ is bi-Lipschitz on $X_W$. Thus
\[
 \dim_H J=\max_W\dim_H J_W\le\dim_H J_U\le\dim_H J.
\]

(ii) For every two-edge path $W\xrightarrow{\mathbf a}W'\xrightarrow{\mathbf b}W''$,
\[
 H_W:=h_{a_W}(D_0)\subseteq W\cap C_{(a_W,0)},\quad
 h_{\mathbf a\mathbf b}(W'')\subseteq C_{\mathbf a\mathbf b}.
\]
The cylinders are disjoint since the second digit of $\mathbf a\mathbf b$ is nonzero. As $H_W$ is open and $h_{\mathbf a\mathbf b}$ is continuous on $\overline{W''}$, we also have $H_W\cap h_{\mathbf a\mathbf b}(\overline{W''})=\varnothing$.
\end{proof}

\section{Pressure and Hausdorff dimension}\label{sec:pressure}\label{subsec:pressure-cgdms}
\subsection{Cylinder areas and pressure}

For an admissible $\mathbf e=(e_1,\ldots,e_n)$, put $i(\mathbf e)=i(e_1)$ and define the cylinder $X_{\mathbf e}$ and the sum $A_n$ of cylinder areas by
\[
 X_{\mathbf e}=\phi_{\mathbf e}(X_{t(\mathbf e)}),\quad
 A_n=\sum_{|\mathbf e|=n}\operatorname{area}(X_{\mathbf e})\quad(n\ge1).
\]
As in $Z_n(t)$, the sum includes all admissible words of length $n$.

\begin{lem}\label{lem:graph-pressure}
Consider a directed multigraph with a finite nonempty vertex set $V$, a countable edge set $E$ and $A_{ef}=1$ exactly when $t(e)=i(f)$. Let each $X_W$ be the closure of a bounded plane domain, with $\operatorname{area}(\partial X_W)=0$. Suppose the M\"obius maps $\phi_e:X_{t(e)}\to X_{i(e)}$ satisfy the open set condition and, for some $K_0\ge1$ and every admissible word $\mathbf e$,
\[
 \sup_{X_{t(\mathbf e)}}|\phi_{\mathbf e}'|\le K_0\inf_{X_{t(\mathbf e)}}|\phi_{\mathbf e}'|.
\]
\begin{enumerate}[label=\textup{(\roman*)}]
\item For $n\ge1$ we have $Z_n(2)\asymp A_n\le\sum_W\operatorname{area}(X_W)$.
Suppose that for some $N\ge1$ each vertex $W$ admits an open set $H_W\subseteq X_W^\circ$ of positive area such that
\[
 H_W\cap X_{\mathbf e}^\circ=\varnothing
 \quad(i(\mathbf e)=W,\ |\mathbf e|=N).
\]
Then for every $n\ge1$,
\[
 A_{n+N}\le(1-c)A_n,\quad c=K_0^{-2}\min_W\frac{\operatorname{area}(H_W)}{\operatorname{area}(X_W)}>0.
\]
In particular, $\bigcap_{n\ge1}\bigcup_{|\mathbf e|=n}X_{\mathbf e}$ has area zero.
\item Assume $\sup_{e\in E}\|\phi_e'\|_{\infty,X_{t(e)}}\le\lambda<1$ and $Z_1(t)<\infty$ for all $t>1$. Suppose some vertex $W$ has distinct loop edges $e_a$ satisfying
\[
 m_a:=\inf_{X_W}|\phi_{e_a}'|>0,\quad
 \sum_a m_a^t\longrightarrow+\infty\quad(t\downarrow1).
\]
Then the finiteness parameter is $1$, $P(1)=+\infty$, and $P$ is finite, continuous and strictly decreasing on $(1,\infty)$ with a unique zero $\delta\in(1,2]$. If $\inf_{n\ge1}A_n>0$, then $\delta=2$. If the sets $H_W$ in \textup{(i)} exist for a common $N$, then $\delta<2$.
\end{enumerate}
\end{lem}
\begin{proof}
(i) Fix $\mathbf e$ of length $n$, and put $W=t(\mathbf e)$ and $f=\phi_{\mathbf e}$. By change of variables and the distortion bound,
\[
 \operatorname{area}(X_{\mathbf e})
 =\int_{X_W}|f'(w)|^2\,d\operatorname{area}(w)
 \asymp\|f'\|_{\infty,X_W}^2.
\]
Since $V$ is finite and $0<\operatorname{area}(X_W)<\infty$ for all $W$, summing gives $A_n\asymp Z_n(2)$ uniformly in $n$. At depth $n$ the cylinder interiors are disjoint by injectivity along the common prefix and the open set condition at the first differing edge. Their boundaries are M\"obius images of null sets, so $A_n\le\sum_W\operatorname{area}(X_W)$.

Suppose the sets $H_W$ exist for a common $N$. Then
\[
 \frac{\operatorname{area}(f(H_W))}{\operatorname{area}(X_{\mathbf e})}
 \ge K_0^{-2}\frac{\operatorname{area}(H_W)}{\operatorname{area}(X_W)}\ge c.
\]
The interiors of the cylinders extending $\mathbf e$ by $N$ edges miss $f(H_W)$. Hence
\[
 \sum_{\substack{|\mathbf u|=N\\i(\mathbf u)=W}}
 \operatorname{area}(X_{\mathbf e\mathbf u})
 \le\operatorname{area}(X_{\mathbf e})-\operatorname{area}(f(H_W))
 \le(1-c)\operatorname{area}(X_{\mathbf e}).
\]
Summing over $|\mathbf e|=n$ gives $A_{n+N}\le(1-c)A_n$. The intersection in \textup{(i)} has area at most $A_{1+kN}\le(1-c)^k A_1\to0$.

(ii) The chain rule gives $Z_{n+m}(t)\le Z_n(t)Z_m(t)$. Since every concatenation of the loops $e_a$ is admissible,
\[
 0<\Big(\sum_a m_a^t\Big)^n\le Z_n(t)\le Z_1(t)^n
 \quad(t\ge0,\ n\ge1).
\]
For $t>1$, the terms $\log Z_n(t)$ are finite and subadditive in $n$. Thus
\begin{equation}\label{eq:pressure-bounds}
 \log\Big(\sum_a m_a^t\Big)\le P(t)
 =\inf_{n\ge1}\frac{\log Z_n(t)}n\le\log Z_1(t)<\infty.
\end{equation}
As $0<m_a\le\lambda<1$, divergence of the loop sum as $t\downarrow1$ gives $\sum_a m_a^t\ge\sum_a m_a=\infty$ for $0\le t\le1$. Thus $Z_n(t)=+\infty$ for all $n\ge1$, the finiteness parameter is $1$ and $P(t)=+\infty$ on $[0,1]$.

By H\"older's inequality, $n^{-1}\log Z_n(t)$ is convex in $t$. Its finite limit $P$ is therefore convex and continuous on $(1,\infty)$. For $t'>t>1$,
\[
 Z_n(t')\le\lambda^{n(t'-t)}Z_n(t),\quad
 P(t')-P(t)\le(t'-t)\log\lambda<0.
\]
By~\eqref{eq:pressure-bounds}, $P(t)\to+\infty$ as $t\downarrow1$. Since $Z_n(2)>0$, part~\textup{(i)} gives $A_n>0$ and
\[
 P(2)=\lim_{n\to\infty}\frac{\log A_n}{n}\le0.
\]
Thus $P$ has a unique zero $\delta\in(1,2]$. If $\inf_{n\ge1}A_n>0$, then $P(2)=0$ and $\delta=2$. If the sets $H_W$ in \textup{(i)} exist, then $0<A_{1+N}\le(1-c)A_1$ gives $c<1$. Hence
\[
 A_{1+kN}\le(1-c)^k A_1
 \quad\Longrightarrow\quad P(2)\le\frac{\log(1-c)}N<0
 \quad\Longrightarrow\quad \delta<2.\qedhere
\]
\end{proof}

\subsection{Digit sums and loops}\label{subsec:loops}

For the rest of this section, use the systems of Subsection~\ref{subsec:cgdms-coding} and Lemma~\ref{lem:range-coding}. Each $\partial X_W$ has area zero. Lemma~\ref{lem:conformal-extension} gives the contraction and distortion bounds of Lemma~\ref{lem:graph-pressure}. For $t>1$, each triple $(P,a,Q)$ specifies at most one edge with word $(a)$. Finiteness of the vertex set and~\eqref{eq:digit-derivative-cgdms} give
\begin{equation}\label{eq:single-digit-sum}
 \sum_{P\xrightarrow{a}Q}\sup_{\overline Q}|h_a'|^t
 \ll_t\sum_{a\in\Ocal}(1+|a|)^{-2t}<\infty.
\end{equation}
The sum converges because $\Ocal$ has rank two. This also applies to cell graphs before grouping, since the branches have no poles on the closures of the terminal cells. For the length-$m$ graph, the chain rule bounds $Z_1(t)$ by the $m$-th power of the one-step sum. For range graphs with variable word lengths we will check $Z_1(t)<\infty$ separately.

For range graphs assume $0\in U$ and $(a)\in\mathcal A$ for all sufficiently large $|a|$. Then $W=U$ contains an open sector at zero. For cell graphs take a sector at zero in $U$ by Lemma~\ref{lem:rational-extension}(i) for length $m$, or in $U\cap B(0,r_*)$ by~\ref{it:domain-symmetry} for radius $r_*$. Shrinking it to avoid the finitely many boundary tangents gives a sector in one cell $W$, inside $B(0,r_*)$ in the latter case by refinement.

Choose $\xi\in K$ in the sector and an integer $q\ge1$ with $a_0=q/\xi\in\Ocal$. Fix $\beta\in\Ocal\setminus\R$. For a sufficiently large integer $L$, put
\[
 a_{j,k}=a_0(Lj+k\beta),\quad j\ge1,\quad 0\le k<j.
\]
These digits are distinct since $\beta\notin\R$. As $|k\beta/(Lj)|\le|\beta|/L$, their reciprocals stay a fixed angle away from the sector sides. Thus~\eqref{eq:digit-derivative-cgdms} gives $h_a(I)\subseteq W$ for $a=a_{j,k}$. For large $L$ this gives a loop at $W$ in the range graph, since $R(U,a)=U$, or at radius $r_*$, since $|a|>2$. In the length-$m$ graph use $a$ followed by $m-1$ copies of $b=a_{1,0}$. The loop has inverse branch $h_a\circ h_b^{\circ(m-1)}$, where $h_b^{\circ(m-1)}$ is the identity for $m=1$ and has derivative bounded away from zero on $\overline W$ for fixed $m$. Since $|a_{j,k}|\asymp j$, the chain rule gives
\[
 m_{a_{j,k}}\gg j^{-2},\quad
 \liminf_{t\downarrow1}\sum_a m_a^t
 \ge\sum_{j=1}^n\sum_{k=0}^{j-1}m_{a_{j,k}}
 \gg\sum_{j=1}^n\frac1j
\]
for every $n\ge1$. This verifies the loop hypothesis of Lemma~\ref{lem:graph-pressure}(ii). Hence whenever $Z_1(t)<\infty$ for all $t>1$, the system is strongly regular, with $0<P(t)<\infty$ for $1<t<\delta$.

\subsection{Dimension of the survivor set}

Whenever $I\subseteq\overline B(0,1)$, we have $1/z\notin I$ for $z\in U\setminus\{0\}$. Thus
\begin{equation}\label{eq:conull-exception}
 I'\setminus S\subseteq\C\cap\bigcup_{\mathbf a}h_{\mathbf a}(\partial I\cup\{0\}),
\end{equation}
a countable union of null sets over all finite words, including the empty word.

\begin{proof}[Proof of Theorem~\ref{thm:cgdms-dimension}]
Subsection~\ref{subsec:loops} gives the common pressure assertions for both cell graphs. In \textup{(i)}, $S$ is conull by~\eqref{eq:conull-exception}. Lemma~\ref{lem:raw-cell-graph}(i) at depth $mn$ gives $A_n=\operatorname{area}(I)$ by translation invariance. Hence Lemma~\ref{lem:graph-pressure}(ii) gives $\delta=2=\dim_H S$.

In \textup{(ii)}, the translates $c_P+H_P$ from Lemma~\ref{lem:raw-cell-graph}(ii) satisfy the hypothesis of Lemma~\ref{lem:graph-pressure}(i). Thus $1<\delta<2$ and $J$ has area zero. Then $\operatorname{area}(S)=0$ by Theorem~\ref{thm:cgdms-all}\textup{(ii)} and invariance of null sets under translations.

Fix $t>\delta$. The cylinders $X_{\mathbf e}$ of depth $n$ cover $J$ and their diameters tend uniformly to zero by contraction. Lemma~\ref{lem:branch-identities}(i) and $P(t)<0$ give
\[
 \sum_{|\mathbf e|=n}\operatorname{diam}(X_{\mathbf e})^t
 \ll_t Z_n(t)=\exp\big(n(P(t)+o(1))\big)\longrightarrow0.
\]
Thus $\dim_H J\le\delta$. Since $\dim_H J_{\rm phys}=\dim_H J$ by translation invariance and finiteness of the vertex set, Theorem~\ref{thm:cgdms-all}(ii) gives
\[
 \dim_H S\le\max\{\dim_H J_{\rm phys},1\}\le\delta.\qedhere
\]
\end{proof}

\begin{lem}\label{lem:range-pressure}
Let a range graph satisfy the hypotheses of Lemma~\ref{lem:range-coding}\textup{(i)}. Suppose $0\in U$, $(a)\in\mathcal A$ for all sufficiently large $|a|$ and $Z_1(t)<\infty$ for all $t>1$. Suppose paths of a common positive length connect all ordered vertex pairs. Then the finiteness parameter is $1$, the system is strongly regular and
\[
 P(1)=+\infty,\qquad P(\delta)=0,\qquad
 \dim_H S=\dim_H J_U=\dim_H J=\delta\in(1,2].
\]
If $I\subseteq\overline B(0,1)$, then $S$ is conull in $I'$ and $\delta=2$. If $O_0$ contains a nonempty open subset of $U$ and each vertex has a one-digit edge to $U$, then $S$ has area zero and $\delta<2$.
\end{lem}
\begin{proof}
Subsection~\ref{subsec:loops} gives the pressure assertions, including uniqueness of the zero. The path hypothesis gives incoming and outgoing edges at every vertex and finite primitivity, hence finite irreducibility. Our partition sums agree with those in~\cite[(3.7)]{CLU19}. By~\cite[Definition~3.7 and Theorem~3.9]{CLU19} and strict decrease on $(1,\infty)$,
\[
 \dim_H J=\inf\{t\ge0:P(t)\le0\}=\delta.
\]
Since $\delta>1$, Lemma~\ref{lem:range-coding}\textup{(i)} gives $\dim_H S=\dim_H J_U=\delta$.

When $I\subseteq\overline B(0,1)$, \eqref{eq:conull-exception} gives $\dim_H S=2$. Under the last hypotheses, translate the open sets in Lemma~\ref{lem:range-coding}\textup{(ii)} by $c_W$. Lemma~\ref{lem:graph-pressure} with $N=2$ gives $\delta<2$, so $\operatorname{area}(S)=0$.
\end{proof}

\section{Applications}\label{sec:applications}
\subsection{Geometric criteria and examples}\label{subsec:examples}
For $d=3$ we also consider the KST algorithm~\cite{KST1976}, with $I'=\{x\zeta+y\bar\zeta:0\le x,y<1\}$ and $\zeta=(1+i\sqrt3)/2$.

\begin{rem}\label{rem:convention}
Let $I$ be a closed translation fundamental domain, either a $K$-rational polygon or a Jordan domain given by a finite Boolean combination of integral Hermitian sign conditions. Each coset of $\Ocal_d$ meets $I$ in a nonempty finite set. Keeping its least point in lexicographic order on $(x,t)$ or $(t,x)$ gives
\[
 I'=I\setminus\bigcup_{\substack{a\in\Ocal_d\cap(I-I)\\a>_{\rm lex}0}}(I+a).
\]
Each interior point is retained as the unique representative of its coset in $I$. The union is finite by compactness of $I-I$, and translation preserves integrality since $F_c(z-a)$ has triple $(A,b-Aa,F_c(-a))$ for integral $c=(A,b,C)$ and $a\in\Ocal_d$. Thus $I'$ is a strict domain satisfying~\ref{it:domain-arithmetic}. Affine conditions suffice for $K$-rational polygons. If $0\in I$ but the rule selects another representative of $\Ocal_d$, replace it by $0$. This preserves~\ref{it:domain-arithmetic}. For $I_{d,R}$ with $d\equiv3\pmod4$, the order $(t,x)$ gives the standard half-open rectangle.
\end{rem}

\noindent\emph{Tiling by translations.} Write $\Ocal_d=\Z+(\tau+i\sqrt d\,b)\Z$, with $(\tau,b)=(0,1)$ for $d\equiv1,2\pmod4$ and $(\tau,b)=(1/2,1/2)$ otherwise. Fix $\ell\in\R$ and a continuous $1$-periodic function $F:\R\to\R$ with $F(x+\tau)-b<F(x)$ for all $x\in\R$. Put
\[
 I=\{x+i\sqrt d\,t:\ell\le x\le\ell+1,\quad F(x+\tau)-b\le t\le F(x)\}.
\]
The translates of $I$ tile the plane. Row $j\in\Z$ consists of the translates $I+n+j(\tau+i\sqrt d\,b)$, $n\in\Z$. At each $x$ the top of row $j$ is the bottom of row $j+1$, since
\[
 jb+F(x-j\tau)=(j+1)b+F(x-(j+1)\tau+\tau)-b.
\]
Within each row the horizontal intervals tile $\R$. Taking both intervals half-open, with their lower endpoints included, gives a strict domain. We use this convention in the examples below when $0\in U$. If $\ell\in\Q$ and $F$ is affine with rational coefficients on each interval of a finite rational subdivision of $[0,1]$, then the half-open domain satisfies~\ref{it:domain-arithmetic}. The same holds for any strict domain formed from relatively open faces, allowing subdivisions at $K$-rational points.

\noindent\emph{Contacts with the unit circle.} Suppose $0\in U$ and $I\subseteq\overline B(0,1)$. Write $Z$ for the set of contacts and $\mathcal N$ for the set of neutral digits, so that
\[
 Z=I\cap\{|z|=1\},\qquad \mathcal N=\{\bar z-w:z,w\in Z\}\cap\Ocal_d.
\]
Then
\[
 \begin{array}{ll}
 Z=\varnothing &\Longrightarrow\ \text{\ref{it:domain-small} with }m=1,\\
 Z\ne\varnothing,\quad \mathcal N=\varnothing
   &\Longrightarrow\ \text{\ref{it:domain-small} with }m=2,\\
 \mathcal N\ne\varnothing
   &\Longrightarrow\ \text{\ref{it:domain-small} fails}.
 \end{array}
\]
If $z\mapsto w$ is a neutral transition with digit $a$, then $a=\bar z-w$ and $g_{-\bar a}(w)=z$. Since $I=\overline U$, $0\in U$ and the translates of $U$ are disjoint, we have $I\cap\Ocal_d=\{0\}$. Repeating the two transitions therefore gives admissible paths of arbitrary length in~\ref{it:domain-small}. In the absence of neutral transitions, $z(w+a)=1$ with $z,w\in I$ gives $|z|<1/2$ for $|a|>3$. For the finitely many remaining digits the pairs in $I^2$ with $z(w+a)=1$ form a compact set on which $|zw|^2<1$. This gives a uniform bound for $m=2$. If $Z\ne\varnothing$, tiling gives an admissible step from each point of $Z$, so $m=1$ is impossible. Since $I\subseteq\overline B(0,1)$, the inversion condition is vacuous. Under the strip bound,~\ref{it:domain-gap} is therefore equivalent to $\mathcal N\subseteq\R$.

\noindent\emph{Polygons symmetric about the real axis.}\label{subsec:interpolation}\label{subsec:other-interpolations}
For $d\equiv3\pmod4$ take $\ell=-1/2$ and $F(x+1/2)=1/2-F(x)$. The lower boundary is then the graph of $-F$, so
\[
 I_F=\{x+i\sqrt d\,t:|x|\le1/2,\ |t|\le F(x)\}.
\]
For a positive piecewise affine $F$, condition~\ref{it:domain-symmetry} holds exactly when every affine piece on $[-1/2,1/2]$ has positive intercept. Indeed, on a piece $F(x)=mx+c$ the derivative of $F(\pm u)/u$ with respect to $u>0$ is $-c/u^2$. The polygon is strictly star-shaped about zero if and only if both ratios are strictly decreasing for $0<u\le1/2$.

We consider two families of translation fundamental polygons $I_F$. In the first, $F(x)=1/4+f(x)/d$. Let $f:\R\to\R$ be continuous and $1$-periodic. Suppose that $f$ is affine with rational coefficients on each interval of a finite rational subdivision of $[0,1]$ and that
\[
 f(x+1/2)=-f(x),\qquad \operatorname{Lip}(f)\le1,\qquad f(0)\ge0.
\]
For $d=15$, we also allow the following family without the Lipschitz restriction. For $\theta,\eta\in\Q$ with $0\le\theta\le1/15$ and $0<|\eta|<(1+\theta)/8$, take $F=F_{\theta,\eta}$ with
\[
 F_{\theta,\eta}(x)=1/4+\theta(1/4-|x|)+\eta s(x)\quad (|x|\le1/2),
 \quad s(x)=4\min\{x,1/2-x\}\quad(0\le x\le1/2),
\]
where $s$ is odd and both functions are extended with period one. For $I_F$ take any $I'$ satisfying~\ref{it:domain-arithmetic}.

\begin{table}[htbp]
\centering
\caption{Conditions~\ref{it:domain-arithmetic}--\ref{it:domain-symmetry} for the examples. A number in column~\ref{it:domain-small} gives $m$.}\label{tab:standard-conditions}\label{tab:disk-tests}\label{tab:profile-tests}
\setlength{\tabcolsep}{6pt}
\begin{tabular}{@{}ll*{4}{c}@{}}
\toprule
Algorithm or domain & Parameters & \ref{it:domain-arithmetic} & \ref{it:domain-small} & \ref{it:domain-gap} & \ref{it:domain-symmetry}\\
\midrule
$\mathrm{CF}(d,\star)$ and $I_F$ & $d\in\mathcal E$ & $\checkmark$ & $1$ & $\checkmark$ & $\checkmark$\\
 & $d\notin\mathcal E\cup\{15\}$ & $\checkmark$ & $\times$ & $\checkmark$ & $\checkmark$\\
 & $d=15$, $F(1/4)=1/4$ & $\checkmark$ & $\times$ & $\times$ & $\checkmark$\\
$I_F$ & $d=15$, $F(1/4)\ne1/4$ & $\checkmark$ & $\times$ & $\checkmark$ & $\checkmark$\\
\midrule
KST & $d=3$ & $\checkmark$ & $3$ & $\times$ & $\times$\\
Shifted rectangles and circular arcs & $d=1,2$ & $\checkmark$ & $1$ or $2$ & $\checkmark$ & $\times$\\
Polygon with vertex $(1+3i\sqrt d)/8$ & $d=7,11$ & $\checkmark$ & $\times$ & $\checkmark$ & $\times$\\
\bottomrule
\end{tabular}
\par\smallskip
{\small For the shifted rectangles and arcs, $m=1$ if $r_I<1$ and $m=2$ if $r_I=1$.}
\end{table}

At $d=15$, put
\[
 M=\{a\in\Ocal_{15}\setminus\R:|a|=2\}
   =\{(\sigma_{1}+i\sqrt{15}\,\sigma_{2})/2:\sigma_{1},\sigma_{2}\in\{-1,1\}\},
 \qquad p_a=\overline a/2,\quad q_a=-a/2.
\]

\begin{proof}[Verification of Table~\ref{tab:profile-tests} for $I_F$]
Write $I=I_F$. For the first family, $2|f(x)|=|f(x)-f(x+1/2)|\le1/2$ gives $F>0$. At an interior point $|x|<1/2$ of each affine piece,
\[
 F(x)-xF'(x)=\frac14+\frac{f(x)-xf'(x)}d\ge\frac14-\frac{1/4+|x|}{d}>0.
\]
For $F=F_{\theta,\eta}$, $s(x+1/2)=-s(x)$ and
\[
 F(0)=\frac{1+\theta}4,\qquad F(\pm1/4)=\frac14\pm\eta,\qquad
 F(\pm1/2)=\frac{1-\theta}4.
\]
The heights and the intercepts $(1+\theta)/4$ and $(1+\theta)/4\pm2\eta$ are positive. Thus both families satisfy~\ref{it:domain-symmetry} by symmetry about the real axis and positivity of the intercepts. The choice of $I'$ gives~\ref{it:domain-arithmetic}.

For $d=3,7,11$, the $1$-Lipschitz bound and $f(\pm1/2)=-f(0)\le0$ give $f(x)\le1/2-|x|$ on $[-1/2,1/2]$. By convexity,
\[
 r_I^2\le\max_{0\le u\le1/2}\left(u^2+\frac{(d/4+1/2-u)^2}{d}\right)
 =\max\left\{\frac{(d+2)^2}{16d},\frac{d+4}{16}\right\}<1.
\]
Thus~\ref{it:domain-small} holds with $m=1$ and $\kappa=r_I^2$, and there are no neutral transitions. For $d\ge19$,
\[
 \sqrt d\,F(x)\ge\frac{d-1}{4\sqrt d}\ge\frac{18}{4\sqrt{19}}>1
 \quad (|x|\le1/2).
\]
Hence $\overline B\subseteq I_F$, and all non-real digits have modulus greater than two.

Now let $d=15$. For a neutral transition $w=g_a(z)$ with $a\notin\R$ we have $2\le|a|=|\bar z-w|\le2$, so equality forces $a\in M$ and $(z,w)=(p_a,q_a)$. Conversely $g_a(p_a)=q_a$ and $g_{-\bar a}(q_a)=p_a$. Since
\[
 \{\Re p_a,\Re q_a\}=\{-1/4,1/4\},\quad
 |\Im p_a|=|\Im q_a|=\sqrt{15}/4,\quad F(-1/4)+F(1/4)=1/2,
\]
both points belong to $I$ exactly when $F(1/4)=1/4$. In that case the neutral cycle rules out~\ref{it:domain-small} and~\ref{it:domain-gap}. Otherwise
\[
 r_I^2\ge\frac1{16}+15\max\{F(-1/4),F(1/4)\}^2>1.
\]
Hence~\ref{it:domain-small} fails. No non-real neutral transition remains, and~\ref{it:domain-symmetry} gives the inversion and strip conditions in~\ref{it:domain-gap}. For the two-parameter family, $F(1/4)=1/4+\eta\ne1/4$.
\end{proof}

For example, $\theta=0$ and $\eta=\varepsilon\in\Q\cap(0,1/12)$ give a polygon omitting exactly one point of each pair $\{p_a,q_a\}$, $a\in M$.

\begin{proof}[Proof of Proposition~\ref{prop:variation}\textup{(ii)} for $d\ne15$]
Taking $f(x)=k\sqrt d\,(1/4-|x|)$ on $[-1/2,1/2]$ gives $I_{d,k}$ in the first family. For $d\ne15$, apply Proposition~\ref{prop:variation}\textup{(i)} by Table~\ref{tab:standard-conditions}, adjoining the side lines. Then $\partial I$ and, by~\eqref{eq:compatible}, every $B_{\mathbf a}$ are unions of cells.
\end{proof}

\noindent\emph{Shifted rectangles and circular arcs.} For $d=1,2$, put $u_j=\max\{\alpha_j,1-\alpha_j\}$ and let
\begin{equation}\label{eq:gaussian-shift}
 I_{\boldsymbol\alpha}=[\alpha_1-1,\alpha_1]+i\sqrt d\,[\alpha_2-1,\alpha_2],\quad
 \boldsymbol\alpha\in\Q^2\setminus\{(1/2,1/2)\},\quad u_1^2+du_2^2\le1.
\end{equation}
For $d=1$ see~\cite[Section 3]{KST25}. To replace two horizontal segments by circular arcs, take
\[
 F_r(x)=\frac35+\frac1{\sqrt d}\sqrt{\max\{0,r^2-(x-x_0)^2\}},\qquad
 (\ell,x_0,R)=
 \begin{cases}
 (-1/4,9/20,1/4)&d=1,\\
 (-1/2,3/10,1/10)&d=2.
 \end{cases}
\]
Extend $F_r$ periodically from $[\ell,\ell+1]$ for $r\in\Q\cap[0,R]$.

\noindent\emph{Polygons.} For $d=3,7,11$ let $I_d$ be given by $|x|\le1/2$, $|t|\le F(x)$ with upper vertices $(x,t)$
\[
 (-1/2,1/4),\quad(-3/8,1/8),\quad(0,1/4),\quad(1/8,3/8),\quad(1/2,1/4).
\]
Here $F(x+1/2)=1/2-F(x)$. For KST take $(\xi,\eta)=(x+t,x-t)\in[0,1]^2$ and $[0,1)^2$ for $I'$.

\begin{proof}[Verification of the last three rows of Table~\ref{tab:disk-tests}]
For the rectangles take $\ell=\alpha_1-1$, $F=\alpha_2$. This gives~\ref{it:domain-arithmetic}. If $r_I^2=u_1^2+du_2^2=1$, neither $u_j$ equals $1/2$, since the other would be irrational. Thus $Z=\{c\}$ with $|\Im c|=\sqrt d\,u_2$. See~\cite[Figure 5(C)]{KST25} for $d=1$ and take $\boldsymbol\alpha=(7/11,6/11)$ for $d=2$.

For $b_*=x_0+3i\sqrt d/5$, the bounds $F_r(x)-1\le t\le F_r(x)$ are equivalent to
\[
 t\le3/5\ \text{or}\ |z-b_*|\le r,\qquad
 t\ge-2/5\ \text{and}\ |z-(b_*-i\sqrt d)|\ge r.
\]
For $I'$, replace both $\le$ signs in the upper bound by $<$ and take the horizontal interval to be $[\ell,\ell+1)$. Clearing denominators proves~\ref{it:domain-arithmetic}. At $r=0$ the squared radii for $d=1,2$ are $369/400$ and $97/100$, respectively. On $\{z:|z-b_*|=r,\ \Im z\ge\Im b_*\}$, $|z|$ attains its maximum $|b_*|+r=1-R+r$ only at $b_*+rb_*/|b_*|$. Thus $Z=\varnothing$ for $r<R$ and $Z=\{b_*/|b_*|\}$ for $r=R$.

In both families $0\in U$ and $|\Re z|<1$ on $I$. If $Z=\{c\}$ then $1<2|\Im c|/\sqrt d<2$, so $\bar c-c\notin\Ocal_d$. Thus $\mathcal N=\varnothing$ and $|Z|\le1$, so both \ref{it:domain-small} and~\ref{it:domain-gap} hold. Condition~\ref{it:domain-symmetry} would require $\alpha_1=\alpha_2=1/2$ for rectangles and $F_r\equiv1/2$ for arcs.

For $I=I_d$, the rational vertices give~\ref{it:domain-arithmetic} and the negative intercept of the leftmost edge $F(x)=-x-1/4$ rules out~\ref{it:domain-symmetry}. Maximizing $|z|^2$ over the vertices gives
\[
 r_I^2=\max\{(d+4)/16,(1+9d)/64\},\quad (r_{I_3}^2,r_{I_7}^2,r_{I_{11}}^2)=(7/16,1,25/16).
\]
Thus $d=3$ gives~\ref{it:domain-small} with $m=1$ and~\ref{it:domain-gap}. For $d=7$ the contacts $(1\pm3i\sqrt7)/8$ form a neutral cycle with digit zero, so~\ref{it:domain-small} fails, as it does for $d=11$ since $r_I>1$.

For $d=7,11$ the vertex bounds give $0<\Re z<1/2$ whenever $z\in I$ and $|z|\ge1$. On $[0,1/2]$ the two pieces of $F$ have positive intercepts $1/4$ and $5/12$, so $1/z=\bar z/|z|^2\in U$ for $|z|>1$. The digit $a$ of any neutral transition satisfies $|\Re a|<1/2$ and $|a|\le2$, forcing $a=0$ since $\Re a\in\tfrac12\Z$ and $\sqrt d>2$. This proves~\ref{it:domain-gap}.

For KST, the lattice coordinates $z=\xi\zeta+\eta\bar\zeta$ give the tiling and~\ref{it:domain-arithmetic}. Since $1\in I$, both strip bounds fail. Since $0\in\partial I$, we verify~\ref{it:domain-small} directly. For a related estimate along $T$-orbits starting in $I'\setminus K$, see~\cite[Section 6]{Park26}. For a path $z_0,z_1,z_2,z_3$ in~\ref{it:domain-small}, $z_j\notin\Ocal$ for $0\le j<3$. Put $L_j=\max\{\xi_j,\eta_j\}$ and
\[
 N_j=|z_j|^2=\xi_j^2-\xi_j\eta_j+\eta_j^2\le L_j^2\le1,\qquad
 (\xi_{j+1},\eta_{j+1})\equiv(\eta_j,\xi_j)/N_j\pmod{\Z^2}.
\]
The only points of modulus one are the three nonzero vertices $1,\zeta,\bar\zeta$. If $N_0,N_1>3/4$, then $1<L_j/N_j<4/3$ for $j=0,1$ since equality $N_j=L_j$ requires a vertex. The coordinates of $z_1$ are therefore $s=L_0/N_0-1\in(0,1/3)$ and $L_1\ge\sqrt{N_1}$, in some order. It follows that
\[
 \{\xi_2,\eta_2\}=\{s/N_1,L_1/N_1-1\},\qquad
 0<\frac{s}{N_1}<\frac{1/3}{3/4}=\frac49,\qquad 0<\frac{L_1}{N_1}-1<\frac13.
\]
Hence $N_2\le L_2^2<16/81$. If instead $\min\{N_0,N_1\}\le3/4$, the other two factors are at most one. Thus $N_0N_1N_2\le3/4$, proving~\ref{it:domain-small} with $m=3$ and $\kappa=3/4$.
\end{proof}

\noindent\emph{Consequences of Table~\ref{tab:standard-conditions}.}
Theorem~\ref{thm:main}\textup{(i)} applies to every $I_F$ with $d\ne15$ and to the polygon in the last row for $d=7$. For $I_F$ the edges can be taken to be single digits, by $r_I<1$ for $d=3,7,11$ and the construction on $B$ for $d\ge19$. For $d=7$ in the last row, the neutral transitions with digit zero prevent~\ref{it:domain-small}, but two digits suffice on open cells. Theorem~\ref{thm:cgdms-all}\textup{(i)} gives finite primitivity for KST, the shifted rectangles and the domains defined by $F_r$.

If $d=15$ and $F(1/4)\ne1/4$, Theorem~\ref{thm:cgdms-all}\textup{(ii)} gives a uniformly contracting system with one digit per edge. The two standard domains have $F(1/4)=1/4$ and require the separate argument in Subsection~\ref{sec:d15}. All domains in Table~\ref{tab:standard-conditions} satisfying~\ref{it:domain-small} or~\ref{it:domain-gap} admit the refinements of Proposition~\ref{prop:variation}\textup{(i)}.

\subsection{Standard algorithms}\label{subsec:standard-domains}
For the standard half-open rectangles associated with~\eqref{eq:rectdomains}, reduce $x$ and $t$ modulo $\Z$ to $[-1/2,1/2)$ when $d\equiv1,2\pmod4$. When $d\equiv3\pmod4$, use
\[
 n=\lfloor 2t+1/2\rfloor,\quad m=\lfloor x-n/2+1/2\rfloor,\quad [z]=m+n\omega_d.
\]
In the latter case the hexagon has the Voronoi description
\begin{equation}\label{eq:voronoi}
 I_{d,H}=\{z:|z|\le|z-a|\text{ for every }a\in\Ocal_d\}.
\end{equation}

Evaluating $|z|$ at the vertices gives
\begin{equation}\label{eq:rectradius}
r_{I_{d,R}}^2=\begin{cases}(d+1)/4,&d\equiv1,2\pmod4,\\ (d+4)/16,&d\equiv3\pmod4,\end{cases}
\quad r_{I_{d,H}}^2=\frac{(d+1)^2}{16d}.
\end{equation}
Among the eight standard domains with $d\in\mathcal E$, the largest radius is $r_{I_{11,R}}=\sqrt{15}/4$.

Each standard polygon $I$ is convex and invariant under conjugation, with $0\in U$. Thus $1/z=\overline z/|z|^2$ gives, for $z\in I$,
\begin{equation}\label{eq:inversionlarge}
 |z|\ge1\ \Longrightarrow\ 1/z\in I,\quad
 |z|>1\ \Longrightarrow\ 1/z\in U.
\end{equation}
If $|z|>1$, then $1/z$ is the only representative of its lattice class in $I$. Hence
\begin{equation}\label{eq:nonzero}
 z,g_a(z)\in I,\quad a\in\Ocal\setminus\{0\}\quad\Longrightarrow\quad |z|\le1.
\end{equation}
For $z\in O_0$ we have $T(z)=1/z\in I'$, so
\[
 T^2(z)=z-[z],\quad T^2(z)=z\ \Longleftrightarrow\ z\in I'.
\]
If $r_I>1$, the nonempty open set $U\cap\{|z|>1\}$ lies in $O_0$ by~\eqref{eq:inversionlarge}. Thus $T^2$ is the identity there and $T$ is not uniformly expanding. More generally, for any strict domain, each $z\in I'\setminus(S\cup K)$ eventually reaches $O_0\cap I'$ since no branch maps a point outside $K$ into $K$. There $T$ has period two, as $\pm1\notin I'$.

For $d\notin\mathcal E\cup\{15\}$ we have
\[
 m_d:=\min_{a\in\Ocal\setminus\R}|a|=
 \begin{cases}\sqrt d,&d\equiv1,2\pmod4,\\ \sqrt{d+1}/2,&d\equiv3\pmod4,\end{cases}
 \quad m_d\ge\sqrt5.
\]

In the second case, $a=m+n\omega_d$ has $|\Re a|\ge1/2$ for odd $n$ and $|\Im a|\ge\sqrt d$ for nonzero even $n$. The minimum is attained at $\omega_d$.
\begin{proof}[Verification of Table~\ref{tab:standard-conditions} for the standard domains]
For $d\equiv3\pmod4$, the inequalities in~\eqref{eq:voronoi} for $a=\pm1,\pm\omega_d,\pm\overline\omega_d$ define the hexagon~\eqref{eq:hex}. Conversely, let $z\in I_{d,H}$ and $a=m+n\omega_d$, with $u=m+n/2$ and $\nu=|n|$. Since $|x|\le1/2$ and $|x|+d|t|\le(d+1)/4$,
\[
 |a|^2-2\Re(\overline a z)
 \ge u^2+\frac{d\nu^2}4-2|u||x|-d\nu|t|
 \ge\begin{cases}
 u^2-|u|,&\nu=0,\\
 (|u|-1/2)^2,&\nu=1,\\
 \bigl(d\nu(\nu-1)-\nu-1\bigr)/4,&\nu\ge2.
 \end{cases}
\]
For $\nu=1$ we use $2|u|-1\ge0$ since $u\in\Z+1/2$. For $\nu\ge2$ we use $u^2-|u|\ge-1/4$. Thus~\eqref{eq:voronoi} holds, with equality for $a\ne0$ possible only for the six lattice points above. By Remark~\ref{rem:convention}, the order $(t,x)$ excludes the sides
\[
 x=1/2,\quad x+dt=(d+1)/4,\quad -x+dt=(d+1)/4.
\]
The order $(x,t)$ replaces the third exclusion by $x-dt=(d+1)/4$, giving the domain of~\cite[Definition 2.1]{KLL25}. Both orders select entire relatively open faces. See also~\cite[Section 1]{ENN22} for the standard domains.

For $d\equiv3\pmod4$, the standard polygons are the domains at the endpoints of the family in~\eqref{eq:interpolation-domain}, so the entries for $I_F$ apply. The other rectangles satisfy~\ref{it:domain-arithmetic} by the rational inequalities defining their faces and~\ref{it:domain-symmetry} by convexity, symmetry and the strip bound. By~\eqref{eq:rectradius}, $r_I<1$ for $d=1,2$, so~\ref{it:domain-small} holds with $m=1$, and~\ref{it:domain-gap} holds as well. Otherwise $r_I>1$ rules out~\ref{it:domain-small}, and $m_d>2$ implies~\ref{it:domain-gap}.
\end{proof}

\noindent\emph{The two starting domains.} For the standard half-open rectangle with $d=5$,
\[
 R_{(0,1)}(I)\ne\varnothing,\quad R_{(0,1)}(I')=\varnothing.
\]
Indeed, $z=1/2+i\in I\setminus I'$ has first two digits $(0,1)$ since $1/z=2/5-4i/5\in I'$ and $z-1=-1/2+i\in I'$. For $u\in I'\cap O_0$, however, $1/T(u)=u\in I'$, so the second digit is also zero.

\begin{proof}[Proof of the partition assertion in Theorem~\ref{thm:main}\textup{(ii)} for $d\ne15$]
For any strict domain formed from relatively open faces, Table~\ref{tab:standard-conditions} verifies the hypotheses of the partition theorem in Section~\ref{sec:regular}. The boundary is a union of cells, so Corollary~\ref{cor:lakein} applies.

For the cell bound, take $I=I_{d,\star}$ with $d\notin\mathcal E\cup\{15\}$. Intersect $I$ with the lines containing its sides and with the coordinate axes, at most eight lines in all. The union of these initial pieces contains $0\in U$ and remains path connected after removal of any point. The signs of the side inequalities distinguish the relatively open faces. By~\eqref{eq:rectdomains}--\eqref{eq:hex} we may take $A_0=0$, $C\in\Z$ and, for the vertical, horizontal and sloping lines respectively,
\[
 b=1,\quad b\in\{i\sqrt d,2i\sqrt d\},\quad b\in\{\pm1+i\sqrt d\}.
\]
Hence $D=|b|^2\in\{1,d,4d,d+1\}$.

Fix $D$ and consider all nonempty clipped images of the initial lines whose chosen defining triples have discriminant $D$. Let $\mathcal T_D$ consist of the triples obtained from the reduced words after omitting any final unpaired $\Phi_0$. Take $b_0=1/2$ and $\rho=19/20$. If $\rho\le |z|,|g_a(z)|\le1$, then $|a|\le1/\rho+1<\sqrt5\le m_d$, so $a$ is real. For each $(A,b,C)\in\mathcal T_D$, the admissible path gives a point $z\in I\cap\Gamma_{(A,b,C)}$. By Proposition~\ref{prop:orbit}\textup{(ii)} and~\eqref{eq:rectradius},
\[
 |A|\ll\sqrt D,\quad |b|\le |A|r_I+|Az+b|\le |A|\sqrt d+\sqrt D\ll d.
\]
Counting with $\Re b\in\tfrac12\Z$ and $\Im b\in\tfrac{\sqrt d}2\Z$ gives
\[
\begin{aligned}
 A\ne0:\quad C&=(|b|^2-D)/A,
 &\#\{(A,b,C)\in\mathcal T_D:A\ne0\}&\ll\sqrt d\cdot d\cdot\sqrt d=d^2,\\
 A=0:\quad |C|&\le2r_I\sqrt D,
 &\#\{(0,b,C)\in\mathcal T_D\}&\ll\sqrt d\cdot1\cdot d=d^{3/2}.
\end{aligned}
\]
The factors count the choices for $A,\Re b,\Im b$ in the first row and for $\Re b,\Im b,C$ in the second, where $|b|=\sqrt D\le2\sqrt d$.

Let $N$ be the number of distinct transported supports of all nonempty clipped images. Restoring the final $\Phi_0$ when present gives
\[
 N\le\sum_D\#\bigl(\mathcal T_D\cup\Phi_0(\mathcal T_D)\bigr)\ll d^2.
\]
Each initial piece is $I\cap\Gamma$ for a line $\Gamma$, so we may take $E_0=\varnothing$ in Lemma~\ref{lem:clipped-graph}. Every vertex lies on two distinct supports, and this remains true in the partition of Lemma~\ref{lem:graph}. Each pair meets at most twice, so each support contains $O(N)$ vertices and hence $O(N)$ open edges. Each face has a boundary edge and each edge borders at most two faces. Consequently,
\[
 |\Pcal|\ll N^2\ll d^4,\quad
 \#\{R_{\mathbf a}(X):\mathbf a\text{ a finite word}\}\le 2^{|\Pcal|}
 \quad(X\in\{I,I'\}).
\]
For $d\in\mathcal E$ there are only finitely many choices of $I$ and $I'$, so enlarging the absolute constant suffices.
\end{proof}

\noindent\emph{Contraction along nonzero digits.} For $I=I_{d,\star}$ with $d\notin\mathcal E\cup\{15\}$, put
\[
L=\begin{cases}
\sqrt d/2,& I=I_{d,R},\ d\equiv1,2\pmod4,\\
\sqrt d/4,& I=I_{d,R},\ d\equiv3\pmod4,\\
\sqrt{d+1}/4,& I=I_{d,H}.
\end{cases}
\]
Then $L^2\ge19/16$ and
\begin{equation}\label{eq:nonreal}
a\in\Ocal\setminus\R,\quad z,g_a(z)\in I\quad\Longrightarrow\quad |z|\le L^{-1}.
\end{equation}
Write $w=g_a(z)$, so $1/z=a+w$. For rectangles, $|\Im a|\ge2L$ and $|\Im w|\le L$ give $|a+w|\ge L$. For hexagons,~\eqref{eq:voronoi} gives $|w|\le|a+w|$, so $2L\le |a|\le2|a+w|$.

\begin{thm}\label{thm:nonzero-dynamics}
Let $I=I_{d,\star}$. In \textup{(i)} and \textup{(iii)} assume $d\ne15$ and take $I'$ to be a union of relatively open faces of $I$.
\begin{enumerate}[label=\textup{(\roman*)}]
\item For $n\ge1$, $\mathbf a\in(\Ocal_d\setminus\{0\})^n$ and $y\in R_{\mathbf a}(I)$,
\[
 |h_{\mathbf a}'(y)|\le
 \begin{cases}
 (15/16)^{n-1},&d\in\mathcal E,\\
 (16/19)^{n-1},&d\notin\mathcal E.
 \end{cases}
\]
\item If $d=15$, no constants $C\in\R$ and $q_0\in(0,1)$ satisfy
\[
 \sup_{R_{\mathbf a}^{\circ}}|h_{\mathbf a}'|\le Cq_0^{|\mathbf a|}
\]
for every word $\mathbf a$ of nonzero digits with $R_{\mathbf a}^{\circ}\ne\varnothing$. Here $|\mathbf a|$ counts digits.
\item For every $z=P/Q\in K\cap I'$ with $P,Q\in\Ocal_d$ and $Q\ne0$, some integer $n$ satisfies
\[
0\le n\le 1+\frac{2\log|Q|}{\log(16/15)},\quad T^n(z)\in\{0\}\cup(O_0\cap I').
\]
On $O_0\cap I'$ we have $T^2=\operatorname{id}$.
\end{enumerate}
\end{thm}

\begin{proof}[Proof of Theorem~\ref{thm:nonzero-dynamics}\textup{(i), (iii)}]
(i) Put $z_0=h_{\mathbf a}(y)\in I$ and $z_j=T^j(z_0)\in I'$ for $1\le j\le n$. Since $z_n=y$,
\[
 |h_{\mathbf a}'(y)|=\prod_{j=1}^n|a_j+z_j|^{-2}
 =\prod_{j=0}^{n-1}|z_j|^2.
\]
For $d\in\mathcal E$ this is at most $r_I^{2n}\le(15/16)^n$ by~\eqref{eq:rectradius}.

Suppose $d\notin\mathcal E\cup\{15\}$. For $z\in I'$ with $|z|\ge1$, we have $1/z\in I'$ and hence $[1/z]=0$. For $|z|>1$ use~\eqref{eq:inversionlarge}. For $|z|=1$, the nonvertical side lines have distance $L>1$ from zero, so $z$ and $1/z=\overline z$ lie in the same relatively open face.

Since $z_j\in I'$ for $1\le j<n$, we have
\[
 a_j=\pm1\quad\Longrightarrow\quad
 |z_j|^2=1+\frac{1-2a_j\Re z_{j-1}}{|z_{j-1}|^2}\ge1
 \quad\Longrightarrow\quad a_{j+1}=0,
\]
a contradiction. Hence every real $a_j$ with $j<n$ satisfies $|a_j+z_j|\ge |a_j|-|\Re z_j|\ge3/2$. Using~\eqref{eq:nonreal} for non-real digits gives
\[
 |z_{j-1}|^2\le
 \begin{cases}
 L^{-2},&a_j\notin\R,\\
 4/9,&a_j\in\R
 \end{cases}
 \ \le\frac{16}{19}\quad(1\le j<n).
\]
Since $|z_{n-1}|^2\le1$ by~\eqref{eq:nonzero}, we obtain $|h_{\mathbf a}'(y)|\le(16/19)^{n-1}$ even for $n=1$, when only the last factor occurs.

(iii) For any representation $z=P/Q$ as in the statement, let $\mathbf a$ be a prefix of length $n\ge1$ containing no zero digit. By~\eqref{eq:rational-denominator}, part~\textup{(i)} and $16/19<15/16$,
\[
 1\le |Q_n|=|Q|\,|h_{\mathbf a}'(T^n(z))|^{1/2}
 \le |Q|(15/16)^{(n-1)/2}.
\]
Thus $n\le1+2\log|Q|/\log(16/15)$. Take $n$ maximal, allowing $n=0$. Then $T^n(z)\in\{0\}\cup(O_0\cap I')$. For $v\in O_0\cap I'$, $T^2(v)=v-[v]=v$ and $T(v)=1/v\ne v$ since $\pm1\notin I$.
\end{proof}

\subsection{The exceptional case \texorpdfstring{$d=15$}{d=15}}\label{sec:d15}\label{sec:parabolic}
Consider $I=I_{15,k}$ in~\eqref{eq:interpolation-domain}. Write $H=\sqrt{15}/2$ and extend $h(x)=H/2+k(1/4-|x|)$ from $[-1/2,1/2]$ to a function of period one. Then $h(x)+h(x+1/2)=H$. The neutral two-cycles on the sides of $I$ violate~\ref{it:domain-gap} and prevent uniform contraction along individual digits. We first study the images of the sides. For the two standard domains, we then group digits into blocks whose inverse branches contract uniformly.

\noindent\emph{Parabolic compositions.} Recall $M$, $p_a$ and $q_a$ from Subsection~\ref{subsec:examples}. For $a\in M$, direct substitution on the Riemann sphere shows that $z\mapsto1/(z-p_a)$ conjugates $g_{-\overline a}\circ g_a$ to translation by $a$. For $n\ge0$, put $P_{2n}=(h_a\circ h_{-\overline a})^n$, so $P_0=\operatorname{id}$. The alternating compositions of the inverse branches are given by
\begin{equation}\label{eq:parabolic-inverse}
 P_{2n}(w)=p_a+\frac{w-p_a}{1-na(w-p_a)},\quad P_{2n+1}=P_{2n}\circ h_a.
\end{equation}
For $z\ne p_a$, the forward iterates satisfy
\begin{equation}\label{eq:alternating-escape}
 (g_{-\overline a}\circ g_a)^n(z)=p_a+\frac{1}{1/(z-p_a)+na}.
\end{equation}

For the next two lemmas fix $d=15$ and an admissible $k$, and let $I=I_{15,k}$. Put
\[
 a=\overline\omega_{15},\quad b=-\omega_{15},\quad p=p_a=\omega_{15}/2,\quad q=q_a=-\overline p,\quad g=g_b\circ g_a.
\]
\begin{lem}\label{lem:parabolic-word}
For each integer $n\ge1$ there is a $Y_n>0$ such that for every $Y\ge Y_n$ the remainders along $(a,b)^n$ satisfy
\[
 \begin{aligned}
 g^j(p-i/Y)&\in U &&(0\le j\le n),\\
 (g_a\circ g^j)(p-i/Y)&\in U &&(0\le j<n).
 \end{aligned}
\]
\end{lem}
\begin{proof}
Since $g_a(p)=q$ and $g_b(q)=p$, we have $g(p)=p$.
Put $\ell(z)=\Im z+k|\Re z|$. Since $\Re p=-\Re q=1/4$ and $\Im p=\Im q=H/2$, near either point we have
\[
 z\in U\quad\Longleftrightarrow\quad
 \ell(z)<\ell(p)=\ell(q)=H/2+k/4,
\]
also for $k=0$. Now $pq=-1$, so $g'(p)=1/(p^2q^2)=1$ and $-ig_a'(p)=i/p^2=(\sqrt{15}-7i)/8$. For fixed $n\ge1$ the chain rule gives
\[
 \begin{aligned}
 \left.\frac{d}{ds}\ell\bigl(g^j(p-is)\bigr)\right|_{s=0}
 &=-1 &&(0\le j\le n),\\
 \left.\frac{d}{ds}\ell\bigl((g_a\circ g^j)(p-is)\bigr)\right|_{s=0}
 &=-\frac{7+k\sqrt{15}}8 &&(0\le j<n).
 \end{aligned}
\]
All $2n+1$ derivatives are negative. Hence for some $\varepsilon>0$ all the remainders lie in $U$ whenever $0<s<\varepsilon$. Take $Y_n>1/\varepsilon$ and set $s=1/Y$ for $Y\ge Y_n$.
\end{proof}

\begin{lem}\label{lem:cap-transitions}
We have $\tfrac12 M\subseteq\partial I$ and
\begin{equation}\label{eq:d15exception}
 g_c(\tfrac12 M)\cap I\subseteq \tfrac12 M\quad(c\in\Ocal).
\end{equation}
Let $z\in\partial I\setminus\tfrac12 M$ satisfy $|\Im z|=h(\Re z)$, so $z$ lies on a nonvertical side, possibly at an endpoint. If $c\in\Ocal\setminus\{0\}$ and $w=g_c(z)\in I$, then
\[
 w\ne0,\quad 1/w\in U,\quad
 \{c'\in\Ocal:g_{c'}(w)\in I\}=\{0\}.
\]
\end{lem}
\begin{proof}
For $z\in\tfrac12 M$ we have $|\Re z|=1/4$ and $|\Im z|=H/2=h(\pm1/4)$, so $z\in\partial I$. Since $0<h<H$, only the rows at heights $0$ and $\pm H$ (with the sign of $\Im z$) can contain $z$ in a translate of $I$. Each row gives a unique representative since $|\Re z|=1/4$. As $2z\in\Ocal$, these representatives are $z$ and $-z$. Inversion permutes $\tfrac12 M$, proving~\eqref{eq:d15exception}.

Reflections in the coordinate axes preserve $I$ and $\Ocal$ and commute with inversion. We may therefore take $z=x+iy$ with $0\le x\le1/2$, $x\ne1/4$ and $y=h(x)$. Put $Q=|z|^2$. Since $y\ge7/(2\sqrt{15})$,
\[
 Q-2x\ge-\frac34+\frac{49}{60}=\frac1{15},\quad
 0\le\frac{x}{Q}<\frac12,\quad
 0<\frac{y}{Q}\le\frac1y\le\frac{2\sqrt{15}}7<H.
\]
Thus $1/z\in I+c$ is possible only in rows $0$ and $-1$. Row $0$ would give $c=0$, so $\Im c=-H$ and $|x/Q-\Re c|\le1/2$. Hence $c=a$ unless $x=0$, when $c$ may also equal $b$. Reflection in the imaginary axis fixes $z$ in this case and interchanges $a$ and $b$.

We may now assume $w=g_a(z)$. Then
\[
 \Re w=x/Q-1/2<0,\quad \Im w=H-y/Q>0.
\]
In particular $w\ne0$. Write $1/w=X+iY$. Since $y-H/2=k(1/4-x)$ and $0\le Hk\le1/2$,
\[
 \begin{aligned}
 Q(|w|^2+2\Re w)
 &=1+x+3Q-2Hy\\
 &=\frac1{16}+(1-Hk)x+\frac{Hk}4+3x^2+3(y-H/2)^2>0.
 \end{aligned}
\]
Thus $-1/2<X<0$ and $Y<0$. Put $u=x-1/4\ne0$ and $v=1-ik$, so $z=p+uv$. By~\eqref{eq:alternating-escape},
\[
 g(z)=1/w-b=p+\frac{uv}{1+auv}.
\]
Using $\Im(av)=-H-k/2$ and $X<0$, we obtain
\[
 Y+h(X)=\Im\bigl((1+ik)(g(z)-p)\bigr)
 =\frac{u^2(1+k^2)(H+k/2)}{|1+auv|^2}>0.
\]
Hence $-h(X)<Y<0$ and $1/w\in U$. Row $-1$ ends at $-H+h(X+1/2)=-h(X)$, and $|X|<1/2$ leaves only the digit $0$ in row $0$.
\end{proof}

\begin{proof}[Proof of Proposition~\ref{prop:variation}\textup{(ii)} for $d=15$]
Now let $d=15$ and $I=I_{15,k}$. Take as initial pieces the closed sides, subdividing the nonvertical ones at $x=0$, and the vertical chord in
\[
 G_0=\partial I\cup(I\cap\{x=0\}).
\]
The chord passes through $0\in U$ and joins distinct boundary points, so $G_0\setminus\{z\}$ is path connected for every $z\in I$. Let $E_0$ consist of all points reachable by admissible paths of length $\ge0$ from the endpoints of the pieces, $0$ or $\tfrac12 M$. Then $g_c(E_0)\cap I\subseteq E_0$ for every $c\in\Ocal$.

Each starting point $z_0$ belongs to $K$. Fix $Q_0\in\Ocal\setminus\{0\}$ with $z_0Q_0\in\Ocal$ and use~\eqref{eq:rational-recurrence}. Convexity and conjugation symmetry give~\eqref{eq:inversionlarge}, so $|z_j|>1$ forces $a_{j+1}=0$ whenever $j<n$. Reading from left to right, pair each unused zero with the next digit if present. Each pair contributes $|z_jz_{j+1}|=1$ to~\eqref{eq:rational-denominator}. Only a final unpaired zero can contribute more than one. Thus
\[
 |Q_n|\le |Q_0|\max\{1,r_I\},\quad
 |z_nQ_n|\le r_I|Q_0|\max\{1,r_I\}.
\]
Both $Q_n$ and $z_nQ_n$ lie in $\Ocal$. Since the lattice is discrete and there are finitely many starting points, $E_0$ is finite.

For each clipped image meeting $I\setminus E_0$, choose a path ending there. It avoids $E_0$ throughout. We track the transported support along this path, even for a singleton image.

Write $\Lambda_s=\{\Re z=s\}\cup\{\infty\}$ and $\Sigma_c=\{|z-c|=1\}$. For the vertical pieces we use
\[
 g_0(\Lambda_0)=\Lambda_0,\quad g_0(\Sigma_0)=\Sigma_0,\quad
 g_0(\Lambda_{s/2})=\Sigma_s,\quad g_0(\Sigma_s)=\Lambda_{s/2}
 \quad(s=\pm1).
\]
Lattice translates meeting $I$ have the form $\Lambda_s$ with $s=0,\pm1/2$ or $\Sigma_c$ with $c\in\Ocal$ and $|c|\le1+r_I$. Real centers can only be $0,\pm1$ since $|\Re z|\le1/2$ on $I$. For $c\notin\R$,
\[
 z\in\Sigma_c,\quad |z|\le1
 \ \Longrightarrow\ 2\le|c|\le |z|+1\le2
 \ \Longrightarrow\ z=c/2\in\tfrac12 M.
\]
Thus on $\Sigma_c\setminus E_0$ with $c\notin\R$ we have $|z|>1$, forcing the next digit, if any, to be zero. If it is the last digit, the support is $g_0(\Sigma_c)$. Otherwise $g_{c'}\circ g_0=\tau_{c'}$ gives another lattice translate. This leaves only finitely many supports.

For a nonvertical piece $S$ there are finitely many possible first digits $c$, since $|c|\le\max_{z\in S}|1/z|+r_I$. If the word starts with $(0,c')$, then
\[
 g_{c'}\circ g_0=\tau_{c'},\quad S_{(0,c')}\subseteq I\cap(S-c').
\]
If $c'=0$, then $z_2=z_0$. Otherwise $z_0$ lies on the common boundary of two adjacent rows. Since $z_0$ and $z_2=z_0-c'$ avoid the endpoints, $h(x)+h(x+1/2)=H$ shows that $S-c'$ coincides locally at $z_2$ with a nonvertical piece. In either case we can continue from $z_2$ along a nonvertical piece supported on the line containing $S-c'$.

If $c\ne0$, Lemma~\ref{lem:cap-transitions} forces the second digit to be zero whenever it occurs. For any third digit $c'$,
\[
 g_{c'}\circ g_0\circ g_c=g_{c+c'},\quad
 S_{(c,0,c')}\subseteq I\cap g_{c+c'}(S).
\]
Replacing the three digits by $c+c'$ preserves the support and the rest of the path, even if $c+c'=0$. By induction on the word length, the only supports needed are the side lines, their finitely many first images along admissible paths and the images of the latter under $g_0$.

By Lemma~\ref{lem:clipped-graph}, $(G,V)$ satisfies the branch conditions and each initial piece is a union of vertices and open edges. Lemma~\ref{lem:graph} gives a cell structure satisfying~\eqref{eq:compatible} and refining the boundary faces and the chord at $x=0$. Thus $I'$ is a union of cells. Since $\{0\}$ is a cell, this gives a finite Markov partition. The boundary is a union of cells, hence so is every $B_{\mathbf a}$ by~\eqref{eq:compatible}.

Finally, let $L=I_{15,k}\cap\{\Re z=1/4\}$. Use $p,a,b,g$ from Lemma~\ref{lem:parabolic-word}. If $L$ were a union of cells of a finite partition satisfying \eqref{eq:compatible}, then the same condition would make every clipped image $L_{(a,b)^n}$ a union of cells, independently of $I'$. But
\[
 \varnothing\ne L_{(a,b)^n}\setminus\{p\}
 \subseteq\left\{z\ne p:\Re\frac{1}{z-p}=\frac n2\right\}
 \quad(n\ge1).
\]
By Lemma~\ref{lem:parabolic-word}, $g^n(p-i/Y_n)\in L_{(a,b)^n}\setminus\{p\}$ since $g$ is injective and fixes $p$. The function $\Re(1/(z-p))$ vanishes on $L\setminus\{p\}$ and increases by $\Re a=1/2$ under $g$. Thus the images are pairwise distinct, impossible for unions of finitely many cells.
\end{proof}

\begin{proof}[Proof of the partition assertion in Theorem~\ref{thm:main}\textup{(ii)} for $d=15$]
Take $k=0$ for the rectangle and $k=1/\sqrt{15}$ for the hexagon in Proposition~\ref{prop:variation}\textup{(ii)}. Both partitions refine the boundary, so Corollary~\ref{cor:lakein} applies. Since there are only finitely many choices of faces for $I'$, the cell bound in Subsection~\ref{subsec:standard-domains} extends to both domains after increasing the constant.
\end{proof}

\begin{proof}[Proof of Theorem~\ref{thm:nonzero-dynamics}\textup{(ii)}]
Apply Lemma~\ref{lem:parabolic-word} with $k=0$ or $1/\sqrt{15}$ and fix $n\ge1$. For $Y\ge Y_n$ all remainders along $(a,b)^n$ starting at $p-i/Y$ lie in $U$, so $y_Y=g^n(p-i/Y)\in R_{(a,b)^n}^{\circ}$. By~\eqref{eq:alternating-escape} and~\eqref{eq:parabolic-inverse}, as $Y\to\infty$,
\[
 y_Y=p+\frac{1}{iY+na}\longrightarrow p,\quad
 |h_{(a,b)^n}'(y_Y)|=|1-na(y_Y-p)|^{-2}\longrightarrow1.
\]
A uniform exponential bound would give $1\le Cq_0^{2n}$ for every $n$. With blocks of fixed length $m\ge1$, it would give $1\le Cq_0^{2n/m}$ for every multiple $n$ of $m$. Both are impossible.
\end{proof}

\noindent\emph{Acceleration.}\label{subsec:inducing15} Set $\mathcal L=\mathcal L_{15}$. Our \emph{accelerated alphabet} consists of the following blocks of length $k+1$.
\begin{equation}\label{eq:induced-blocks}
\begin{cases}
 (b),& k=0,\ b\in\mathcal L\setminus M,\\
 (a_1,\ldots,a_k,b),& k\ge1,\ a_1\in M,\ a_{j+1}=-\overline{a_j}\ (1\le j<k),\ b\in\mathcal L\setminus\{-\overline{a_k}\}.
\end{cases}
\end{equation}
A block has length one if its first digit lies outside $M$. Otherwise it ends at the first index $j\ge2$ for which $a_j\ne-\overline{a_{j-1}}$, where $a_{k+1}=b$. Thus the alphabet is prefix-free.

Write $f=P_k\circ h_b$ for the inverse branch of a block and $p_f$ for its pole. Here $P_0=\operatorname{id}$, and for $k\ge1$ we use~\eqref{eq:parabolic-inverse} with $a=a_1$. In Lemma~\ref{lem:induced-geometry} let $D$ be any of $I_{15,R}$, $I_{15,H}$ and $\overline B$.

\begin{lem}\label{lem:induced-geometry}
For $a\in\mathcal L$, $z\in D\setminus\{0\}$ and $w=g_a(z)\in D$,
\begin{equation}\label{eq:neutral15}
 |h_a'(w)|\le1,\quad |h_a'(w)|=1\ \Longrightarrow\ a\in M,\quad (z,w)=(p_a,q_a).
\end{equation}
There exist $\lambda<1$ and $\delta>0$ such that for all three choices of $D$ and every path $z_0,\ldots,z_{k+1}=w$ in $D$ whose word is a block of the form~\eqref{eq:induced-blocks},
\begin{equation}\label{eq:induced-derivative}
 |f'(w)|\le\lambda,\quad |w-p_f|\ge\delta,\quad
 |f'(w)|\asymp(k+1)^{-2}(1+|b|)^{-2},
\end{equation}
with comparison constants independent of $D$, the block and the path.

No infinite trajectory $z_j=g_{a_j}(z_{j-1})$ in $B$ satisfies $a_j\in M$ and $a_{j+1}=-\overline{a_j}$ for all sufficiently large $j$. The same holds for regular survivors of both standard polygons and all interpolating polygons at $d=15$.
\end{lem}
\begin{proof}
By~\eqref{eq:nonzero} and the definition of $\overline B$, we have $|h_a'(w)|=|z|^2\le1$. Suppose $|z|=1$. The strip bound then forces $a=\bar z-w$ to be non-real. In $\overline B$ we have $|w|\le1$ by definition, and in $I_{15,H}$ we have $|w|\le|w+a|=1$ by~\eqref{eq:voronoi}. In $I_{15,R}$ we have
\[
 \sqrt{15}/2\le|\Im a|\le |\Im z|+|\Im w|\le\sqrt{15}/2,
\]
so $|\Re z|=1/4$ and $z\in\tfrac12 M$. It follows from~\eqref{eq:d15exception} that $|w|=1$. In all three cases $2\le|a|\le1+|w|\le2$. Equality forces $a\in M$ and $w=-a/2$, proving~\eqref{eq:neutral15}.

For $k=0$, $b\notin M$ gives $|h_b'(w)|<1$. For $k\ge1$ put $q=q_{a_k}$. Both factors in the derivative of $h_{a_k}\circ h_b$ have modulus at most one. By~\eqref{eq:neutral15},
\[
 |(h_{a_k}\circ h_b)'(w)|=1\quad\Longrightarrow\quad h_b(w)=q
 \quad\Longrightarrow\quad b\in M,\quad p_b=q,
\]
where the second implication uses $|h_b'(w)|=|q|^2=1$. But $p_b=q$ would give $b=-\overline{a_k}$, contrary to~\eqref{eq:induced-blocks}.

As $|b|\to\infty$, both $h_b$ and $h_b'$ tend to zero uniformly on the three domains. For bounded $b$ only finitely many choices of $(b)$ or $(a_k,b)$ occur. The corresponding paths of one or two steps form compact sets in $D^2$ or $D^3$, since a step $x\mapsto y$ with digit $c$ is given by $x(y+c)=1$. Thus for some $\lambda<1$ and $0<\eta\le1$,
\[
 \begin{aligned}
 |h_b'(w)|&\le\lambda &&(k=0),\\
 |(h_{a_k}\circ h_b)'(w)|&\le\lambda,\quad |h_b(w)-q|\ge\eta &&(k\ge1).
 \end{aligned}
\]
Applying~\eqref{eq:neutral15} to the preceding steps gives $|f'(w)|\le\lambda$.

For $k\ge1$, $q=p_{a_1}$ if $k$ is even and $q=q_{a_1}$ if $k$ is odd. Differentiating~\eqref{eq:parabolic-inverse} gives $|P_k'(\xi)|=|k+1-k\xi/q|^{-2}$ in both cases. Hence
\[
 p_f=\frac{k}{(k+1)q}-b,\quad
 |f'(w)|=\frac{1}{(k+1)^2|w-p_f|^2}.
\]
We have $|w+b|\ge1$ by~\eqref{eq:neutral15} and $|w+b-1/q|=|w+b|\,|h_b(w)-q|$, so
\[
 \begin{aligned}
 |w-p_f|&\ge |w+b|-\frac{k}{k+1}\ge\frac1{k+1},\\
 \eta|w+b|&\le |w+b-1/q|\le |w-p_f|+\frac1{k+1}\le2|w-p_f|.
 \end{aligned}
\]
For $k=0$ the formula for $|f'(w)|$ holds with $p_f=-b$. Thus in all cases
\[
 \frac{\eta}{2}|w+b|\le |w-p_f|\le |w+b|+1\le2|w+b|.
\]
Since $|w+b|\ge1$ and $w$ is bounded, $|w+b|\asymp 1+|b|$. This proves~\eqref{eq:induced-derivative} with $\delta=\eta/2$.

Finally, suppose a trajectory in $B$ satisfies $a_j\in M$ and $a_{j+1}=-\overline{a_j}$ for all $j>N$. Then $|p_{a_j}|=1$ and $h_{a_j}(p_{a_{j+1}})=p_{a_j}$. Applying Lemma~\ref{lem:branch-identities}\textup{(ii)} to $z_{N+n}$ and $p_{a_{N+n+1}}$ gives, for $n\ge1$,
\[
 |z_N-p_{a_{N+1}}|
 \le\operatorname{diam} h_{(a_{N+1},\ldots,a_{N+n})}(\overline B(0,1))
 \le\frac{2}{2n+1}.
\]
This forces $|z_N|=1$, contrary to $z_N\in B$. By Lemma~\ref{lem:survivor-moduli}, regular survivors in all the stated polygons stay in $B$ with digits in $\mathcal L$. Their digit sequences therefore split into infinitely many blocks of~\eqref{eq:induced-blocks}.
\end{proof}

\noindent\emph{Non-real digits and the nonvertical sides.} For $I=I_{15,k}$ as in~\eqref{eq:interpolation-domain} and $U=I^\circ$, every $a\in\Ocal_{15}\setminus\R$ satisfies
\begin{equation}\label{eq:nonreal-cap-extension}
 h_a(w)\in U\quad\big(w\in U,\ w=0\text{ or }1/w\notin U\big).
\end{equation}
Indeed, $|1/a|\le1/2$ and $|\Re(1/a)|<1/2$, while $|\Im z|\ge7/(2\sqrt{15})>2/3$ on the nonvertical sides. Thus $h_a(0)\in U$. If $w\in U\setminus\{0\}$ and $1/w\notin U$, conjugation and convexity give $|w|<1$. Since $a,a\pm1$ are non-real lattice points,
\[
 \min_{s\in\{0,\pm1\}}|a+tw+s|\ge2-t|w|>1
 \quad\Longrightarrow\quad h_a(tw)\in B\quad(0\le t\le1).
\]
At a first contact with $\partial I$ for some $t>0$, the point $h_a(tw)$ would lie on a nonvertical side outside $\tfrac12 M$. Since $g_a(h_a(tw))=tw\in U$, Lemma~\ref{lem:cap-transitions} would give $1/(tw)\in U$, hence $1/w=t/(tw)\in U$ by convexity, a contradiction.

\subsection{Range graphs for the standard algorithms}\label{subsec:standard-range-graphs}

For $d\notin\mathcal E$ the alphabet consists of single digits in $\mathcal L_d$ if $d\ne15$ and of the blocks in~\eqref{eq:induced-blocks} if $d=15$. We determine the open ranges at block endpoints. For $U=I_{d,\star}^\circ$ or $U=B$, put
\[
 D_s=\{z\in U:|z-s|>1\},\quad V_s=\{z\in U:s\Re z>0\}\quad(s=\pm1),\qquad W_a=R(U,a)\quad(a\in\mathcal L_d).
\]
For $I_{15,R}$ we also use $N=\{(3s+i\sqrt{15}\,\tau)/2:s,\tau=\pm1\}$ with independent signs.

\begin{lem}\label{lem:live-ranges}
Let $d\notin\mathcal E$. For each standard domain, the range graph of Subsection~\ref{subsec:range-graphs} has vertices $U,D_{\pm1}$ and, when $d\equiv3\pmod4$, $V_{\pm1}$. Only the graph for $I_{15,R}$ has further vertices, namely the eight sets $W_a$ with $a\in M\cup N$. Each vertex has a one-digit edge to $U$. Every ordered pair of vertices is joined by a path of length three. All vertex boundaries consist of finitely many arcs and segments.

For $U=B$, the nonempty sets $R(B,\mathbf a)$ for finite words in $\mathcal L_d$ are precisely $B,D_{\pm1}$ and, when $d\equiv3\pmod4$, $V_{\pm1}$. Each contains a nonempty open interval of $\R$.
\end{lem}
\begin{proof}
For $w\in W_a$ we have
\[
 h_a(w)\in D_s\iff s\Re(w+a)<1/2,\qquad h_a(w)\in V_s\iff s\Re(w+a)>0.
\]
Since $|\Re w|<1/2$ and $2\Re a\in\Z$, every nonempty range obtained from $D_s$ or $V_s$ equals $W_a$ except possibly in the following two cases.
\[
 R(D_s,a)=W_a\cap V_{-s}\quad(s\Re a=1/2),\qquad
 R(V_s,a)=W_a\cap V_s\quad(\Re a=0).
\]
For real $a\in\mathcal L_d$ and $w\in U$, we have $|h_a(w)|<2/3$. The nonvertical sides of the standard polygons lie at distance greater than $2/3$ from the origin. Thus $h_a(w)$ lies in $U$ if and only if $|w+a\pm1|>1$ for both signs. In particular, $W_{2s}=D_{-s}$ and $W_a=U$ for $|a|\ge3$.

For non-real $a$ we have $W_a=U$ except possibly for $I_{15,R}$. In all other cases $B\subseteq U$ and $|w+b|>1$ for $w\in U$ and $b=a,a\pm1$, so $h_a(w)\in B$. For $U=B$ the inequality follows from $|b|\ge2$ and $|w|<1$. For the remaining rectangles it follows from $|\Im w|<|\Im b|/2$ and $|\Im b|/2>1$. For hexagons, $|w+b|>|b|/2\ge1$ by~\eqref{eq:voronoi}.

For $d\notin\mathcal E$, the sets $U$ and $V_s$ are convex. Each $z\in D_s$ with $s\Re z\ge0$ can be joined horizontally to $V_{-s}\subseteq D_s$, since $U$ is convex and symmetric about the imaginary axis and $|z-s|$ increases as $s\Re z$ decreases. Thus $D_s$ is connected. The points $0,\pm1/4,i/2$ distinguish $U,D_{\pm1},V_{\pm1}$. Each contains an open real interval. If $d\equiv1,2\pmod4$, every digit has integral real part, so no transition from $U$ or $D_{\pm1}$ reaches $V_s$.

For $d\equiv3\pmod4$ put $b_s=(-s+3i\sqrt d)/2$. The transition rules give the following paths. We omit those involving $V_s$ when $d\not\equiv3\pmod4$.
\[
 D_s\xrightarrow{-3s}U,\quad V_s\xrightarrow{3s}U,\quad U\xrightarrow{3}U,\qquad
 U\xrightarrow{-2s}D_s,\quad U\xrightarrow{2s}D_{-s}\xrightarrow{b_s}V_s.
\]
Even for $d=15$, each of these digits forms a block by itself. The next calculation also verifies $W_{b_s}=U$ for $I_{15,R}$.

Now take $I=I_{15,R}$ and $a\notin\R$. Write $w+a=u+i\sqrt{15}\,v$. For $w\in U$,
\[
 h_a(w)\in U\quad\Longleftrightarrow\quad u^2+15v^2>\max\{2|u|,4|v|\}.
\]
Since $u^2-2|u|\ge-1$ and $15v^2-4|v|\ge-4/15$, both inequalities hold if $|v|>3/4$ or $|u|>2$. Thus $W_a=U$ for non-real digits outside $M\cup N$. Throughout the rectangle $|v|>1/4$. For fixed real part, the difference between the two sides of each inequality increases with $|v|$. Both inequalities hold on the real axis in $U$, where $|v|\ge1/2$. Hence the vertical segment from any point of $W_a$ to the real axis lies in $W_a$, proving connectedness. The boundary consists of arcs and segments of the defining circles and lines.

Put $p(X,Y)=(X+i\sqrt{15}\,Y)/200$ and $P=\{p(\pm80,\pm48),p(\pm80,\pm49)\}$ with independent signs. For $s=\operatorname{sgn}\Re a$ and $\tau=\operatorname{sgn}\Im a$, substitution gives
\[
 P\setminus W_a=\begin{cases}
 \{p(\pm80,-49\tau),p(-80s,-48\tau)\},&a\in M,\\
 \{p(-80s,-49\tau)\},&a\in N.
 \end{cases}
\]
These eight sets are pairwise distinct. Each contains $0$ but omits a point of $P$, so none equals any of $U,D_{\pm1},V_{\pm1}$.

For $a\in M\cup N$, every open $W\subseteq U$ and every $b\in\Ocal_{15}\setminus\{0\}$, we have
\[
 R(W\cap W_a,b)=R(W,b).
\]
Indeed, if $y\in R(W,b)$, then $h_b(y)\in W$. Moreover, $1/h_b(y)=y+b\notin U$ since distinct lattice translates of $U$ are disjoint. It follows that $h_b(y)\in W_a$ by~\eqref{eq:nonreal-cap-extension}.

Intersecting a range with $W_a$ thus leaves the next transition unchanged. For words over $\mathcal L_{15}$, the only additional ranges are $W_a\cap V_{-s}$, obtained from $D_s$ when $a\in M$ and $2\Re a=s$. None occurs at a block endpoint. Indeed, if a block ends in $a\in M$, its penultimate digit $c$ belongs to $M$ by~\eqref{eq:induced-blocks}. For the last transition, the possible source sets are $U$ and $V_{\pm1}$ once we omit the intersection with $W_c$. None gives the extra range arising from $D_s$. Induction on blocks completes the classification.

For $I_{15,R}$ we also have
\[
 W_a\xrightarrow{3}U\quad(a\in M\cup N),\quad
 U\xrightarrow{a}W_a\quad(a\in N),\quad U\xrightarrow{(a,a)}W_a\quad(a\in M).
\]
Indeed, for $a\in M$ the pair $(a,a)$ is one block since $a\ne-\overline a$, and the transition identity gives $R(W_a,a)=W_a$. Every vertex reaches $U$ in one block and is reached from $U$ in at most two. Repeating the loop at $U$ as needed gives paths of exactly three blocks.
\end{proof}

\begin{rem}\label{rem:raw-counts}
For $I_{15,R}$, words of nonzero digits give exactly $18$ nonempty open ranges for either starting domain by~\eqref{eq:open-transition}. Of these, $13$ are graph vertices. The words $(-2s,a)$ with $a\in M$ and $2\Re a=s$ give four more ranges $W_a\cap V_{-s}$. These meet $P$ in the four distinct pairs $\{p(-80s,48\tau),p(-80s,49\tau)\}$, while each vertex contains at least four points of $P$. The remaining range $D_0=U\cap\{|w|>1\}$ is nonempty and misses the real axis. Indeed, $h_{\pm1}(w)$ lies in the strip precisely when $|w|>1$. Then $|w\pm1|>1$ and $|\Im h_{\pm1}(w)|\le|\Im w|$, so $R(U,\pm1)=D_0$. The transition rules yield only $D_0$ or $\varnothing$ for $\pm1$, and $R(D_0,b)=\varnothing$ for $b\ne0$ by~\eqref{eq:nonzero}.
\end{rem}

\begin{proof}[Proof of the coding and dimension assertions in Theorem~\ref{thm:main}\textup{(ii)}]
For $d\in\mathcal E$ use all digits $a\ne0$. Since $r_I<1$ excludes zero digits, the vertices are the components of all nonempty $R_{\mathbf a}^\circ$, including $U$. These interiors are independent of the boundary representatives. Corollary~\ref{cor:lakein} gives finitely many ranges for the standard half-open domain. Each component contains a two-dimensional cell and has boundary in the finite one-skeleton. Hence there are finitely many vertices.

Apply Lemma~\ref{lem:rational-extension}(i) to each of these vertices $W$ using the standard half-open domain, which satisfies~\ref{it:domain-arithmetic} and~\ref{it:domain-small}. Let $\mathbf b=(b_1,\ldots,b_\ell)$ be the resulting word. Starting at $W_0=W$, we deduce inductively from the choice of $\mathbf b$ and~\eqref{eq:range-transition-cgdms} that
\[
 h_{(b_{j+1},\ldots,b_\ell)}(U)\subseteq R(W_{j-1},b_j)\quad(1\le j\le\ell),
\]
taking $W_j$ to be the component containing the connected set on the left. Since $r_I<1$, each $b_j$ is nonzero. The empty suffix gives $W_\ell=U$. Every vertex is reachable from $U$, and $0\in U$ gives a loop there for large $|a|$. By~\eqref{eq:loop-padding}, all ordered pairs of vertices are connected by paths of the same length.

For $d\notin\mathcal E$, Lemma~\ref{lem:live-ranges} gives finite primitivity. By Lemma~\ref{lem:survivor-moduli}, regular survivors use only digits in $\mathcal L_d$. For $d=15$, Lemma~\ref{lem:induced-geometry} shows that each such sequence is an infinite concatenation of blocks.

By continuity on the sphere, all intermediate remainders of an inverse branch lie in $I$ up to the boundary of the terminal domain. For $d\ne15$ and an edge $W\xrightarrow{a}Q$, we have
\[
 |h_a'(w)|=|w+a|^{-2}\le
 \begin{cases}
 r_I^2,&d\in\mathcal E,\\
 16/19,&d\notin\mathcal E
 \end{cases}
 \qquad(w\in\overline Q)
\]
by~\eqref{eq:rectradius},~\eqref{eq:nonreal} and the strip bound $|w+a|\ge3/2$ for real $|a|\ge2$. This also bounds the distance from $-a$ to $\overline Q$ uniformly away from zero. For $d=15$ both bounds follow from~\eqref{eq:induced-derivative}. Lemma~\ref{lem:range-coding} now gives the coding assertions.

For $t>1$ and $d\ne15$,~\eqref{eq:single-digit-sum} gives $Z_1(t)<\infty$. At $d=15$, connectedness of the nonempty ranges at block endpoints gives at most one edge per initial vertex and block. For fixed $k,b$ there are at most four blocks, so~\eqref{eq:induced-derivative} gives
\[
 Z_1(t)\ll_t\sum_{k\ge0}(k+1)^{-2t}
 \sum_{b\in\mathcal L_{15}}(1+|b|)^{-2t}<\infty.
\]
All sufficiently large digits occur as one-digit words. For $d\in\mathcal E$ we have $r_I<1$. Otherwise $U\cap\{|z|>1\}$ is a nonempty open subset of $O_0$ by~\eqref{eq:rectradius} and~\eqref{eq:inversionlarge}, and every vertex has a one-digit edge to $U$. Lemma~\ref{lem:range-pressure} completes the proof.
\end{proof}

\begin{rem}
At $d=15$, a set of blocks in~\eqref{eq:induced-blocks} is finite exactly when both $k$ and $|b|$ are bounded. For example, fix $a\in M$. By the transitions in the proof of Lemma~\ref{lem:live-ranges}, the blocks $(a,-\overline a)^n(3)$, $n\ge1$, give distinct loops at $U$ in both standard range graphs, although every digit has modulus at most $3$.
\end{rem}

\subsection{Common regular survivors and the proof of Theorem~\ref{thm:main}\textup{(i)}}\label{subsec:common}

\begin{lem}\label{lem:common-survivors}
For every $I$ in Proposition~\ref{prop:variation}\textup{(iii)}, $S_{\rm reg}(I)$ consists exactly of the initial points of infinite trajectories in $B$ with digits in $\mathcal L_d$. For each finite word $\mathbf a$ in $\mathcal L_d$,
\[
 T^{|\mathbf a|}\big(C_{\mathbf a}\cap S_{\rm reg}(I)\big)
 = S_{\rm reg}(I)\cap R(B,\mathbf a),
\]
where $R(B,\mathbf a)$ uses $U=B$ in~\eqref{eq:range-transition-cgdms}.
\end{lem}
\begin{proof}
For the standard domains and the interpolating polygons, Lemma~\ref{lem:survivor-moduli} gives the forward implication. In Theorem~\ref{thm:main}\textup{(i)} with $d\notin\mathcal E$, the covering radius of $\Ocal_d$ exceeds one by~\eqref{eq:voronoi} and~\eqref{eq:rectradius} (using the rectangle when $d\equiv1,2\pmod4$). Thus $\overline B\subseteq I$ and $B\subseteq U$. If $u\in U$ and $|u|>1$, then $1/u\in B$, forcing digit zero. At $|u|=1$, a nonzero digit would give a remainder of modulus greater than one, since $|\bar u-a|\ge |a|-1>1$ for non-real $a$, while $|\Re u-a|>1$ for integers $|a|\ge2$ and~\eqref{eq:unit-digit-strip} applies to $\pm1$. Thus a regular survivor stays in $B$ and uses only $\mathcal L_d$ by~\eqref{eq:unit-digit-strip}.

Conversely, suppose
\[
 z_j\in B,\quad z_{j+1}=g_{a_{j+1}}(z_j),\quad a_{j+1}\in\mathcal L_d\quad(j\ge0).
\]
It suffices to prove $z_j\in U$ for all $j$, since $U\subseteq I'$ forces $[1/z_j]=a_{j+1}$. For $d\ne15$ we have $B\subseteq U$ for the general domains as just shown, for the standard domains by~\eqref{eq:rectdomains}--\eqref{eq:hex}, and for the interpolating polygons by the lower bound for $\sqrt d\,F$ in Subsection~\ref{subsec:examples}.

It remains to treat $I=I_{15,k}$, including both standard polygons. For each $n\ge1$, the range $R(B,(a_1,\ldots,a_n))$ contains $z_n$. By Lemma~\ref{lem:live-ranges} we may choose
\[
 z_n^{(n)}\in R(B,(a_1,\ldots,a_n))\cap(\R\setminus\Q),\quad
 z_{\ell-1}^{(n)}=h_{a_\ell}(z_\ell^{(n)})\in B\quad(1\le\ell\le n).
\]
We show by backward induction that $w=z_\ell^{(n)}$ satisfies $w\in U\setminus\{0\}$ and $1/w\notin U$. This holds for $\ell=n$ since $w$ is real and $0<|w|<1/2$. For $\ell\ge1$, put $a=a_\ell$. Then
\[
 \begin{aligned}
 a\notin\R&\ \Longrightarrow\ h_a(w)\in U
       \quad\text{by~\eqref{eq:nonreal-cap-extension}},\\
 a\in\R&\ \Longrightarrow\ |h_a(w)|\le (|a|-|\Re w|)^{-1}<2/3.
 \end{aligned}
\]
In the real case $h_a(w)\in B$ and $|\Im z|>2/3$ on the nonvertical sides, so again $h_a(w)\in U$. Since $a\ne0$, disjointness of the translates of $U$ gives $1/h_a(w)=a+w\notin U$.

For fixed $j\ge0$ and $n>j$, Lemma~\ref{lem:branch-identities}(ii) applied to $z_n,z_n^{(n)}\in B$ and the word $(a_{j+1},\ldots,a_n)$ gives
\[
 \operatorname{dist}(z_j,I)\le |z_j-z_j^{(n)}|\le\frac{2}{2(n-j)+1}\longrightarrow0.
\]
Thus $z_j\in I$ for every $j$. Since $B$ misses the vertical sides and $\tfrac12 M$, Lemma~\ref{lem:cap-transitions} gives
\[
 z_j\in\partial I
 \ \Longrightarrow\ \{c\in\Ocal:g_c(z_{j+1})\in I\}=\{0\}
 \ \Longrightarrow\ a_{j+2}=0,
\]
contrary to $a_{j+2}\in\mathcal L_{15}$. Hence every $z_j$ lies in $U$.

If $z\in C_{\mathbf a}\cap S_{\rm reg}(I)$, then $T^{|\mathbf a|}(z)\in S_{\rm reg}(I)\cap R(B,\mathbf a)$. Conversely, for any $y$ in this intersection, there is a path in $B$ with word $\mathbf a$ ending at $y$. Continuing along the trajectory of $y$ gives
\[
 h_{\mathbf a}(y)\in C_{\mathbf a}\cap S_{\rm reg}(I),\quad
 T^{|\mathbf a|}(h_{\mathbf a}(y))=y.\qedhere
\]
\end{proof}

\begin{proof}[Proof of Proposition~\ref{prop:variation}\textup{(iii), (iv)}]
By Lemma~\ref{lem:common-survivors}, $I$ and $I_0$ have the same regular survivors. Let $a$ be the first digit of $z\in S_{\rm reg}(I)$ for $I$. The first remainder is again a regular survivor, so
\[
 1/z-a\in S_{\rm reg}(I)=S_{\rm reg}(I_0)\subseteq I_0^\circ.
\]
Since every strict domain for $I_0$ contains $I_0^\circ$, the first digit and remainder agree for both domains. Iteration gives $\mathbf a_I(z)=\mathbf a_{I_0}(z)$.

In particular, $I$ and any standard domain $I_{d,\star}$ have the same regular survivors. A point surviving in only one of the two domains must therefore reach its boundary. Hence
\[
 S(I)\mathbin\triangle S(I_{d,\star})
 \subseteq\C\cap\bigcup_{\mathbf a}h_{\mathbf a}
 \bigl(\partial I\cup\partial I_{d,\star}\bigr),
\]
where $\mathbf a$ runs over all finite words, including the empty word. Both boundaries consist of finitely many arcs and segments, so the right-hand side lies in a countable union of generalized circles. Theorem~\ref{thm:main}\textup{(ii)} now gives
\[
 \dim_H\bigl(S(I)\mathbin\triangle J_{I_{d,\star}^\circ}\bigr)\le1.
\]
In particular, for the Dirichlet--Voronoi domain $I_0$ we have $\dim_H S(I_0)=\delta_d\in(1,2)$ by Theorem~\ref{thm:main}\textup{(ii)}. Since $\delta_d>1$, it follows that $\dim_H S(I)=\dim_H J_{U_0}=\delta_d$. Taking $I$ to be any standard domain shows that its pressure zero is also $\delta_d$.
\end{proof}

\begin{proof}[Proof of Theorem~\ref{thm:main}\textup{(i)}]
If $d\in\mathcal E$, then
\[
 \operatorname{area}(I)=\operatorname{covol}(\Ocal_d)
 \le\sqrt{11}/2<\sqrt3/2+\pi/3=\operatorname{area}(B),
\]
so $I\subseteq\overline B$. We verify~\ref{it:domain-gap}. The inversion condition is vacuous. For a neutral transition $z\mapsto w$ with digit $a=\bar z-w$, both $|\Im z|$ and $|\Im w|$ lie in $[\sqrt3/2,1]$. Thus
\[
 |\Im a|\in[0,1-\sqrt3/2]\cup[\sqrt3,2].
\]
For $d\in\mathcal E$, the only possibilities for a non-real digit are $d=1$, $|\Im a|=2$, or $d=3$, $|\Im a|=\sqrt3$. In the former case $z=\pm i$, and in the latter $z=(\pm1\pm i\sqrt3)/2$. Both contradict $I\cap\Ocal_d=\{0\}$, since $0\in U$. Theorems~\ref{thm:lakein}, \ref{thm:cgdms-all}\textup{(i)} and~\ref{thm:cgdms-dimension}\textup{(i)}, together with Lemma~\ref{lem:range}, give all the assertions, with $m=2$ or, if $r_I<1$, $m=1$.

If $d\notin\mathcal E$, the covering radius exceeds one, so $B\subseteq U$. For $z\in I$ with $|z|>1$ we have $1/z\in B$. Since $d\ne15$, non-real digits have modulus greater than two. Thus~\ref{it:domain-gap} holds. Theorem~\ref{thm:lakein} yields a finite Markov partition, and the assertion about cylinder ranges follows from Lemma~\ref{lem:range}.

Take the one-digit graph of Theorem~\ref{thm:main}\textup{(ii)} for the Dirichlet--Voronoi domain $I_0$ and replace each vertex $W$ by $W\cap B$, keeping the translations $c_W$. For $a\in\mathcal L_d$ and $w\in B$, we have $|a+w|\ge2-|w|>1$, so $h_a(w)\in W$ implies $h_a(w)\in W\cap B$. Thus each transition in~\eqref{eq:range-transition-cgdms} restricts to the same transition on intersecting both vertices with $B$. By Lemma~\ref{lem:live-ranges} the resulting vertices are $B$, $D_{\pm1}$ and, for $d\equiv3\pmod4$, $V_{\pm1}$, defined with $U=B$. The points $0,\pm1/4,i/2$ distinguish them. Both $B$ and $V_s$ are convex, and each point of $D_s$ can be joined to $V_{-s}$ by a horizontal segment in $D_s$. Finite primitivity and the open set condition persist, and the derivative and pole bounds on the smaller closures give conformal extensions by Lemma~\ref{lem:conformal-extension}.

For each infinite path the nested compact images in the original coordinates are contained in the corresponding images for $I_0$. Their unique limit points therefore coincide. For a finite path $\mathbf e$ ending at $W$ with digit word $\mathbf a$, we have $|\phi_{\mathbf e}'(c_W+w)|=|h_{\mathbf a}'(w)|$ for $w\in\overline W$. By Lemma~\ref{lem:conformal-extension}, the supremum of $|h_{\mathbf a}'|$ on $\overline W$ is at most $K_0$ times its supremum on $\overline{W\cap B}$, with $K_0\ge1$ independent of the path. Summing over the same paths gives
\[
 K_0^{-t} Z_n^{I_0}(t)\le Z_n^B(t)\le Z_n^{I_0}(t)\qquad(n\ge1,\ t\ge0),
\]
so the finiteness parameter and pressure are unchanged. Proposition~\ref{prop:variation}\textup{(iv)} gives $\dim_H S(I)=\delta_d<2$ and $\dim_H(S(I)\mathbin\triangle J_{U_0})\le1$. Since $J_{U_0}\subseteq J_{\rm phys}$ and $\dim_H(J_{\rm phys}\setminus S(I))\le1$ by Subsection~\ref{subsec:cgdms-coding}, we have $\dim_H(S(I)\mathbin\triangle J_{\rm phys})\le1$. Hence $\dim_H J=\dim_H J_{\rm phys}=\delta_d$ by translation invariance and $\delta_d>1$, and $S(I)$ has area zero since $\delta_d<2$.
\end{proof}

\end{document}